\documentclass[11pt,a4paper]{amsart}
\usepackage[utf8]{inputenc}
\usepackage[T1]{fontenc}
\usepackage[english]{babel}
\usepackage{lmodern,microtype}
\usepackage{needspace}
\usepackage{amsmath,amssymb,amsthm,mathtools,mathrsfs}
\usepackage[margin=2.7cm]{geometry}
\usepackage[hidelinks]{hyperref}
\usepackage{bookmark}
\numberwithin{equation}{section}
\newtheorem{theorem}{Theorem}[section]
\newtheorem{lemma}[theorem]{Lemma}
\newtheorem{proposition}[theorem]{Proposition}
\newtheorem{corollary}[theorem]{Corollary}
\theoremstyle{definition}
\newtheorem{definition}[theorem]{Definition}
\theoremstyle{remark}
\newtheorem{remark}[theorem]{Remark}
\newcommand{\E}{\mathbb E}
\newcommand{\R}{\mathbb R}
\newcommand{\Z}{\mathbb Z}

\newcommand{\one}{\mathbf 1}
\newcommand{\cA}{\mathcal A}
\newcommand{\cE}{\mathcal E}
\newcommand{\qt}{q_*}
\newcommand{\ct}{c_*}

\DeclareMathOperator{\diam}{diam}
\DeclareMathOperator{\supp}{supp}
\newcommand{\norm}[1]{\left\lVert#1\right\rVert}
\newcommand{\ip}[2]{\left\langle#1,#2\right\rangle}
\hypersetup{
 pdftitle={On the Distribution of Dense Golomb Rulers},
 pdfauthor={Patrizio Cintioli},
 pdfsubject={Sharp WT optimization, symmetric witnesses, and uniform distribution},
 pdfkeywords={Sidon sets, dense Golomb rulers,
 window-and-table triples, sharp WT constant,
 symmetric WT witnesses, diameter bounds,
 distribution of marks, maximum-gap estimates}
}
\title{On the Distribution of Dense Golomb Rulers}

\author{Patrizio Cintioli}
\address{Mathematics Division, School of Science and Technology,
University of Camerino, 62032 Camerino, Italy}
\email{patrizio.cintioli@unicam.it}
\urladdr{https://patrizio-cintioli.github.io/}



\begin{document}

\begin{abstract}
The infimum of $2\sqrt{\alpha\beta}$ over the window-and-table triples
of Carter, O'Bryant, and Tao is exactly $4\sqrt2/3$. The same value is
the infimum of $\alpha+\beta$.
A dual-certificate argument using positive finite
measures proves $\alpha\beta\ge8/9$ for every
WT triple, including signed witnesses.
Explicit finite strong witnesses approach this bound both in
the deterministic class and, separately, in the class where every window
and every table is symmetric. These results determine the exact
optimization problems underlying Conjectures~5.2 and~5.3 of the cited
work and disprove both strict inequalities in its Conjecture~7.1.
The construction uses a renewal measure associated with a decreasing
triangular window; a finite mixture of centered uniform windows gives
the symmetric witnesses. The same renewal construction yields a diameter
lower bound with a positive term $8n/(9\gamma)$ and an explicit exclusion
of the critical diameter regime.
A first-moment primitive estimate then establishes
the positional assertion of Conjecture~4.1, with
constants and thresholds uniform over all strong
WT triples, strengthening the fixed-triple result
of Bado. A separate counting argument gives an
alternative proof of the largest-gap bound obtained
by Bado, with additive error two.
Together, these results establish
Conjecture~4.1 in its stated uniform form.

\end{abstract}

\maketitle

\section{Introduction and main results}\label{sec:intro}

For an integer $\gamma\geq1$, a \emph{$\gamma$-Golomb ruler} is a finite
set $\cA\subseteq\Z$ such that each nonzero difference has at most
$\gamma$ representations as an ordered pair of points of $\cA$.
The case $\gamma=1$ is that of a Sidon set. After translation, write
\[
 \cA=\{0=a_1<a_2<\cdots<a_n=D\},\qquad D=\diam(\cA).
\]

Golomb rulers are combinatorial objects at the intersection of additive
number theory and discrete optimization: the restriction on repeated
differences is a Sidon-type condition, while minimizing the diameter
asks how closely the marks can be packed. They are also relevant to
practical design problems, including channel allocation in optical
telecommunications~\cite{ThingShumRao}, sparse antenna configurations
and radio-astronomical arrays~\cite{Drakakis,FaradzhevaEtAl}, and
coding-theoretic constructions~\cite{Drakakis}. These applications
motivate the study of short rulers and the distribution of their marks;
the results below concern the underlying mathematical questions rather
than a particular engineering implementation.

Carter, O'Bryant, and Tao~\cite{COT} introduced the \emph{window-and-table}
method (WT, short for ``Window and Table'') for diameter and
distribution estimates for these sets.
A WT triple $(v,\alpha,\beta)$ records a support scale, the excess
squared norm of a table, and the squared norm of a window, subject to
a mean convolution inequality. The random window and table have a finite
joint law and need not be independent. A witness is \emph{strong} when
both functions are nonnegative. The complete definition is recalled in
Section~\ref{sec:WT}.
This paper establishes their Conjecture~4.1 with a positional remainder
uniform over the strong WT triples, determines
the exact infima underlying their Conjectures~5.2 and~5.3, and disproves
both strict inequalities in their Conjecture~7.1. All references to the
numbering of that paper refer to arXiv:2610.36207v1. Set
\begin{equation}\label{eq:sharp-constants}
 \qt=\frac{4\sqrt2}{3},\qquad \ct=\frac{2\sqrt2}{3},\qquad
 \ct^2=\frac89.
\end{equation}

\subsection{The sharp WT optimization problem}

\begin{theorem}[The sharp WT constant]\label{thm:wt-sharp}
Every WT triple, without the strong assumption, satisfies
\begin{equation}\label{eq:wt-product}
 \alpha\beta\geq\frac89.
\end{equation}
Moreover,
\begin{align}
 \inf_{\text{all WT triples}}2\sqrt{\alpha\beta}
 &=\inf_{\text{strong WT triples}}2\sqrt{\alpha\beta}\notag\\
 &=\inf_{\text{deterministic WT witnesses}}2\sqrt{\alpha\beta}\notag\\
 &=\inf_{\text{deterministic strong WT witnesses}}2\sqrt{\alpha\beta}
 =\qt.\label{eq:wt-infima}
\end{align}
\end{theorem}

To state the symmetry result precisely, call a witness at length $\sigma$
\emph{atomwise symmetric} if each window is symmetric about $v/2$ and
each table about $(\sigma-v)/2$. These are the midpoints of the
\emph{prescribed support intervals}, not necessarily of the actual
supports. The witnesses constructed below have $\sigma=2v$, so both
functions in every atom have the same center.

\begin{theorem}[Symmetric witnesses]\label{thm:sym-sharp}
There are finite strong WT witnesses with $\sigma=2v$, with every window
and every table individually symmetric about $v/2$, and with
$\alpha\beta\longrightarrow8/9$. Consequently,
\begin{equation}\label{eq:symmetric-infima}
 \inf_{\text{atomwise symmetric WT}}2\sqrt{\alpha\beta}
 =\inf_{\text{atomwise symmetric strong WT}}2\sqrt{\alpha\beta}
 =\qt.
\end{equation}
The infima are also $\qt$ when symmetry is required only of the
expectations. In fact, every WT triple admits a finite witness invariant
in law under simultaneous reflection about the prescribed midpoints,
without any change in its parameters.
\end{theorem}

The deterministic near-optimal witnesses are asymmetric, while the
atomwise symmetric near-optimal witnesses use a finite mixture. No
claim is made about the infimum in the intersection of the deterministic
and atomwise symmetric classes, or about attainment by a finite witness.

\begin{corollary}[The optimization conjectures]\label{cor:optimization}
The exact infima underlying Conjectures~5.2 and~5.3 of~\cite{COT} are
\begin{equation}\label{eq:sum-infimum}
 \inf_{\mathrm{WT}}(\alpha+\beta)
 =\inf_{\mathrm{WT}}2\sqrt{\alpha\beta}
 =\frac{4\sqrt2}{3}=1.885618083164\ldots .
\end{equation}
The same equalities hold separately in each of the strong,
deterministic, deterministic strong, atomwise symmetric, and atomwise
symmetric strong classes, and in the classes with symmetry in
expectation. In the notation of~\cite[Conjecture~7.1]{COT},
\begin{equation}\label{eq:three-infima}
 x_1=x_2=x_3=\frac{4\sqrt2}{3},
\end{equation}
where $x_3$ may use either atomwise symmetry or symmetry in expectation.
Thus neither of the proposed strict inequalities $x_1<x_2$ and
$x_1<x_3$ holds.
\end{corollary}

In Conjectures~5.2 and~5.3, the lower bounds are written as
$\alpha+\beta\gtrsim1.886$ and $2\sqrt{\alpha\beta}\gtrsim1.886$.
The authors explicitly leave $\gtrsim$ imprecise and allow values
slightly below $1.886$. Equation~\eqref{eq:sum-infimum} gives an exact
answer to that optimization problem; it is not a proof of literal
inequalities with the number $1.886$. Corollary~\ref{cor:optimization}
follows from Theorems~\ref{thm:wt-sharp} and~\ref{thm:sym-sharp} by
balancing the two energy parameters under dilation; the deduction is
given at the end of Section~\ref{sec:symmetric}.

\subsection{Distribution and gaps in dense rulers}

Conjecture~4.1 of~\cite{COT} asks for two improvements in the
coefficients of the distribution bounds. For the marks, the expression
$\sqrt{8\alpha\beta}$ inside an outer square root is replaced by
$2\sqrt{\alpha\beta}$. For the gaps, $\sqrt{8\beta(\alpha+v)}$ is
replaced by $2\sqrt{\beta(\alpha+v)}$. The former is not a factor
$\sqrt2$ improvement in the whole mark coefficient: at $b=0$, that
factor is $2^{1/4}$. The following results give the requested bounds
with constants and thresholds independent of the strong WT triple
being compared.

A recent preprint of Bado~\cite{Bado} proves the
largest-gap assertion of~\cite[Conjecture~4.1]{COT},
with additive error two, and establishes the
conjectured positional coefficient for each fixed
strong WT triple. In the positional estimate,
however, Bado's remainder is
$O_{\gamma,b,\delta,v,\alpha,\beta}(n^{3/2})$.
Thus his result does not establish a remainder
uniform over the strong WT triples. By contrast,
the remainder in the formulation of
\cite[Conjecture~4.1]{COT} is
$O_{\gamma,b,\delta}(n^{3/2})$, which, under the
usual interpretation of the subscripts, calls
for precisely this uniformity.

The present paper supplies that uniformity:
both the remainder constant and the validity
threshold in the positional estimate depend
only on $\gamma$ and $b$, and are independent
also of $\delta$. Together with the largest-gap
bound, this establishes Conjecture~4.1 in its
stated uniform form. The counting argument
given below provides an alternative proof of
the largest-gap estimate obtained by Bado,
whose results also control sums of several
largest gaps.

The uniformity in the distribution estimate rests on a common
first-moment bound, rather than a uniform bound on the prescribed window
support. For each cardinality, we choose a finite explicit WT witness and
translate its window and the associated table in opposite directions.
The translated window has a fixed shape for fixed $\gamma$, even though
the support parameter of the original witness increases with $n$.
Its first absolute moment is therefore independent of $n$; see
Lemma~\ref{lem:cdf} and Section~\ref{sec:marks}.

\begin{theorem}[Uniform distribution]\label{thm:marks}
Fix an integer $\gamma\geq1$ and a real number $b<\qt$. There exist
$C=C(\gamma,b)>0$ and $n_0=n_0(\gamma,b)$ such that every
$\gamma$-Golomb ruler with $n\geq n_0$ and
\begin{equation}\label{eq:diam-assumption}
 D\leq\frac{n^2-bn^{3/2}}{\gamma}
\end{equation}
satisfies, for every $1\leq\ell\leq n$,
\begin{equation}\label{eq:marks-main}
 \left|a_\ell-\frac{\ell}{n}D\right|
 \leq\frac{n^{7/4}}{\gamma}
 \sqrt{\frac{\ell}{n}\left(1-\frac{\ell}{n}\right)(\qt-b)}
 +Cn^{3/2}.
\end{equation}
After increasing $C$, the same constants work simultaneously for
$0<\delta\leq1/2$ and all indices with
$\min\{\ell,n-\ell\}\leq\delta(n+1)$ in the estimate
\begin{equation}\label{eq:marks-endpoint}
 \left|a_\ell-\frac{\ell}{n}D\right|
 \leq\frac{n^{7/4}}{\gamma}\sqrt{\delta(1-\delta)(\qt-b)}
 +Cn^{3/2}.
\end{equation}
\end{theorem}

\begin{theorem}[The largest gap]\label{thm:gap}
Every $\gamma$-Golomb ruler with $n>\gamma$ satisfies
\begin{equation}\label{eq:gap-unconditional}
 \max_{1\leq i<n}(a_{i+1}-a_i)
 \leq D-\frac{n^2}{\gamma}
       +\frac{2\sqrt2}{\gamma}n^{3/2}+2.
\end{equation}
Under~\eqref{eq:diam-assumption}, this gives
\begin{equation}\label{eq:gap-main}
 \max_{1\leq i<n}(a_{i+1}-a_i)
 \leq\frac{2\sqrt2-b}{\gamma}n^{3/2}+2.
\end{equation}
\end{theorem}

\subsection{The diameter bound and the critical regime}

The sharp construction also gives a positive linear
correction term in the diameter bound. This term is
needed to treat the threshold $b=\qt$ without losing
uniformity.

\begin{theorem}[Diameter and critical exclusion]\label{thm:critical}
For every integer $\gamma\geq1$ and every $\gamma$-Golomb ruler with
$n\geq\max\{16,\gamma+1\}$,
\begin{equation}\label{eq:diam-explicit}
 \begin{split}
 D\geq{}&\frac{n^2-\qt n^{3/2}+\ct^2n-\ct^3\sqrt n}{\gamma}-1\\
 &\quad-\frac{12}{\gamma}n^{3/2}
                  \left(\frac23\right)^{(2\sqrt n-7)/3}.
 \end{split}
\end{equation}
In particular,
\begin{equation}\label{eq:diam-asymptotic}
 D\geq\frac{n^2-\qt n^{3/2}+(8/9)n}{\gamma}
       -O_\gamma(\sqrt n).
\end{equation}
If $n\geq\max\{1600,5\gamma\}$, then
\begin{equation}\label{eq:critical-margin}
 D-\frac{n^2-\qt n^{3/2}}{\gamma}
 \geq\frac{4n}{9\gamma}-1\geq\frac{11}{9}>0.
\end{equation}
\end{theorem}

The diameter argument also applies to real
$1$-separated rulers in the sense of
Notik~\cite{Notik}. Corollary~\ref{cor:real-rulers}
below improves the coefficient of $n^{3/2}$
in her general asymptotic lower bound.

\begin{corollary}[Conjecture~4.1 of Carter, O'Bryant, and Tao~\cite{COT}]\label{cor:conjecture}
Fix $\gamma\geq1$ and $b\in\R$. There exist $C=C(\gamma,b)>0$ and
$n_0=n_0(\gamma,b)$ such that, for every strong WT triple
$(v,\alpha,\beta)$ and every $\gamma$-Golomb ruler with $n\geq n_0$
satisfying~\eqref{eq:diam-assumption},
\begin{align}
 \left|a_\ell-\frac{\ell}{n}D\right|
 &\leq\frac{n^{7/4}}{\gamma}
   \sqrt{\delta(1-\delta)\bigl(2\sqrt{\alpha\beta}-b\bigr)}
   +Cn^{3/2},\label{eq:cot-marks}\\
 \max_{1\leq i<n}(a_{i+1}-a_i)
 &\leq\frac{2\sqrt{\beta(\alpha+v)}-b}{\gamma}n^{3/2}+2.
   \label{eq:cot-gaps}
\end{align}
Here~\eqref{eq:cot-marks} holds for every $0<\delta\leq1/2$ and every
$\ell$ with $\min\{\ell,n-\ell\}\leq\delta(n+1)$.
Both $C$ and $n_0$ are independent of the WT triple and of $\delta$.
For $b\geq\qt$, there are no such rulers once
$n\geq\max\{1600,5\gamma\}$; in particular the square root is needed
only in the nonempty regime $b<\qt$.
\end{corollary}

The proof of the mark estimate uses a single explicit family of
witnesses depending on $n$, with a uniformly bounded first absolute
moment after coordinated translation. An arbitrary compared WT triple
enters only through $2\sqrt{\alpha\beta}\geq\qt$. The critical and
supercritical values $b\geq\qt$ are handled by
Theorem~\ref{thm:critical}, not by taking a limit in constants that may
depend on $\qt-b$.

\subsection{Structure of the proof}

Section~\ref{sec:WT} records the definitions, elementary operations,
and reflection symmetrization. The renewal measure in
Section~\ref{sec:renewal} serves two purposes: it constructs the
deterministic strong witnesses in Section~\ref{sec:triangular}, and
it supplies the dual certificate in Section~\ref{sec:dual} proving the
matching universal lower bound. Section~\ref{sec:symmetric} expresses the
autocorrelation of the triangular window as a
mixture of autocorrelations of centered uniform
windows.

A finite discretization, a positive coverage repair,
and an exact plateau truncation give the symmetric witnesses.

The remaining sections concern rulers. Section~\ref{sec:diameter}
proves the diameter bound and the critical exclusion.
Section~\ref{sec:cdf} proves a support-independent primitive estimate,
which is applied in Section~\ref{sec:marks} to obtain uniform control of
all marks, including the endpoints. Section~\ref{sec:gaps} gives the
separate maximum-gap argument and completes the proof of
Corollary~\ref{cor:conjecture}. Every lemma used in these deductions is
proved in the paper.

\section{WT witnesses and elementary operations}\label{sec:WT}

For real-valued functions, write $\widetilde f(x)=f(-x)$,
$f*g(x)=\int_\R f(y)g(x-y)\,dy$, and
$\ip{f}{g}=\int_\R f(x)g(x)\,dx$. Reflection of a measure is defined
by the map $x\mapsto-x$.
Unless a larger class is explicitly specified, by a
random pair of functions $(w,t)$ we mean a pair taking
one of finitely many values $(w_i,t_i)$ with probabilities
$p_i\geq 0$, where $\sum_i p_i=1$.
The functions $w$ and $t$ need not be independent.
Each pair $(w_i,t_i)$ with $p_i>0$ is called an
\emph{atom} of the joint distribution.
Pairs of probability zero may be omitted.

WT windows and tables are bounded and compactly supported.
The support $\supp f$ of a measurable function
is understood as its essential support.
Thus, compact support means that the function
vanishes almost everywhere outside a bounded interval.

Throughout, $\E$ denotes expectation with
respect to the finite \emph{joint} law: if $(w,t)=(w_i,t_i)$ with
probability $p_i$, then $\E[X(w,t)]=\sum_i p_i X(w_i,t_i)$; in particular
$\E(w*t)=\sum_i p_i(w_i*t_i)$. For $g\in L^2(\R)$, our norm convention is
\[
  \norm{g}_2^2=\int_\R |g(x)|^2\,dx,
  \qquad
  \E\norm{t}_2^2=\sum_i p_i\int_\R|t_i(x)|^2\,dx.
\]
We use $\norm{g}_1$ and $\norm{g}_\infty$ for the usual $L^1$ and
$L^\infty$ norms. Equalities between functions may be read almost
everywhere. We use the continuous representative of an $L^2*L^2$
convolution when evaluating coverage at an endpoint.

\begin{definition}[WT and strong WT, {\cite[Definition~2.1]{COT}}]
\label{def:WT}

A triple $(v,\alpha,\beta)$ of positive real numbers is
\emph{WT} if there are a length $\sigma\geq2v$
and a pair of random functions $(w,t)$ with a finite
joint distribution such that the support, normalization, and
plateau conditions below hold in every
realization, while the energy and convolution
conditions hold in expectation:
\begin{align}
 &\supp w\subseteq[0,v],\quad \int_\R w=1,
 &&\E\norm{w}_2^2\leq\beta,\label{eq:WT-window}\\
 &\supp t\subseteq[-v,\sigma],\quad
 t=1\text{ on }(0,\sigma-v),
 &&\E\norm{t}_2^2\leq\sigma+\alpha,\label{eq:WT-table}
\end{align}
and
\begin{equation}\label{eq:WT-coverage}
 K:=\E(w*\widetilde w)\geq0\text{ on }\R,
 \qquad \E(w*t)\geq1\text{ on }(0,\sigma).
\end{equation}
The data $(\sigma;w,t)$ are called a
\emph{WT witness} for the triple $(v,\alpha,\beta)$.
The triple is \emph{strong WT} if it has such a witness with $w,t\geq0$.
It has a \emph{deterministic witness} if the joint distribution is concentrated on a single pair of functions.
\end{definition}

\begin{definition}[Symmetry of a witness]\label{def:symmetry}
A WT witness at length $\sigma$ is \emph{atomwise symmetric} if, for
every atom $i$,
\begin{equation}\label{eq:sym-definition}
 w_i(v-x)=w_i(x),\qquad t_i(\sigma-v-x)=t_i(x)
 \quad\text{almost everywhere}.
\end{equation}
It is \emph{symmetric in expectation} if the same identities hold for
$\E w$ and $\E t$. The centers are the midpoints $v/2$ and
$(\sigma-v)/2$ of the prescribed intervals $[0,v]$ and $[-v,\sigma]$.
They are common to all atoms, and coincide when $\sigma=2v$.
\end{definition}

For every WT witness, $K$ is continuous, even, positive definite and
compactly supported. Moreover,
\begin{equation}\label{eq:kernel-basic}
 \int_\R K=1,\qquad
 0\leq K(x)\leq K(0)=\E\norm{w}_2^2\leq\beta.
\end{equation}
These assertions follow from autocorrelation, the atomwise mass condition,
and Cauchy--Schwarz; pointwise positivity of $w$ is not required.

\begin{lemma}[Extension and dilation]\label{lem:WT-operations}
The window law of a WT witness may be kept fixed while the table length
is changed to any $\sigma\geq2v$, with the same parameters.
For every $\tau>0$, the triple
\begin{equation}\label{eq:WT-scaling}
 (v/\tau,\alpha/\tau,\beta\tau)
\end{equation}
is also WT. Both operations preserve the strong and deterministic
properties when present.
\end{lemma}
\begin{proof}
Suppose the original length is $\sigma_0\geq2v$. For any
$\sigma\geq2v$, define in each realization
\[
 t_\sigma(x)=
 \begin{cases}
 t(x),&-v\leq x\leq0,\\
 1,&0<x<\sigma-v,\\
 t(x+\sigma_0-\sigma),&\sigma-v\leq x\leq\sigma,\\
 0,&\text{otherwise}.
 \end{cases}
\]
The boundary energies are unchanged and the central energy changes by
$\sigma-\sigma_0$. For $0<x<v$ the convolution is unchanged, for
$v\leq x\leq\sigma-v$ it equals $\int w=1$, and for
$\sigma-v<x<\sigma$ it equals the original convolution at
$x+\sigma_0-\sigma$. The assumptions $\sigma,\sigma_0\geq2v$ keep the
two boundary checks separate. These facts hold equally for signed
functions. Continuity extends the mean coverage to $[0,\sigma]$.

For dilation use $w_\tau(x)=\tau w(\tau x)$ and
$t_\tau(x)=t(\tau x)$. Then
$w_\tau*t_\tau(x)=w*t(\tau x)$, the new length is $\sigma/\tau$,
and the squared norms of $w,t$ are multiplied by $\tau,1/\tau$,
respectively. The kernel becomes $\tau K(\tau x)$.
\end{proof}

\begin{lemma}[A boundary lower bound]\label{lem:gap-barrier}
Every WT triple satisfies $\beta(\alpha+v)\geq2$.
\end{lemma}
\begin{proof}
Put $B=\E\norm{w}_2^2>0$. Endpoint coverage and Cauchy--Schwarz
on the product of the probability space with $[0,v]$ give
\[
 1\leq\E\int_0^v w(y)t(-y)\,dy
 \leq\sqrt{B\,\E\int_{-v}^0t(x)^2\,dx}.
\]
The same argument at $\sigma$ gives
$\E\int_{\sigma-v}^\sigma t^2\geq1/B$.
The central plateau has squared norm $\sigma-v$, hence
\[
 \sigma+\alpha\geq\E\norm{t}_2^2
 \geq\sigma-v+\frac2B.
\]
Thus $\alpha+v\geq2/B\geq2/\beta$.
This is the boundary inequality also recorded in~\cite[Section~5]{COT}.
\end{proof}

\begin{proposition}\label{prop:mean-symmetry}
Every WT triple has a finite witness invariant in law under simultaneous reflection of the window and table about the midpoints of their prescribed support intervals. In particular the expectations are symmetric. Strongness is preserved.
\end{proposition}
\begin{proof}
For a witness at length $\sigma$, define
\[
w_i^{\mathrm r}(x)=w_i(v-x),\qquad
t_i^{\mathrm r}(x)=t_i(\sigma-v-x).
\]
The prescribed support constraints, the mass of the window, the plateau, and both squared norms are preserved. Also
\[
w_i^{\mathrm r}*t_i^{\mathrm r}(x)=(w_i*t_i)(\sigma-x),\qquad
w_i^{\mathrm r}*\widetilde{w_i^{\mathrm r}}=w_i*\widetilde w_i.
\]
Give each of $(w_i,t_i)$ and $(w_i^{\mathrm r},t_i^{\mathrm r})$ probability $p_i/2$. The mean coverage is the average of two quantities at least one on $(0,\sigma)$, and the new law is invariant under the reflection. This mixes \emph{pairs}, not the two functions independently.
\end{proof}

Averaging each function separately would introduce uncontrolled cross-convolutions. Proposition~\ref{prop:mean-symmetry} does not make individual atoms symmetric; Theorem~\ref{thm:sym-sharp} requires the different construction in Section~\ref{sec:symmetric}.

\section{A renewal measure}\label{sec:renewal}
The renewal measure introduced in this section is the
main analytic ingredient of the paper. It will be used
both to construct near-optimal WT witnesses and to
establish the matching universal lower bound.

A key property is that subtracting Lebesgue measure
on the positive half-line leaves a finite signed measure,
with an atom at the origin and an exponentially decaying
density away from the origin.

Let $H=\one_{(0,\infty)}$ and let $u_0=\one_{[0,1]}$ be the uniform
probability density on $[0,1]$. We use $u_0^{*0}=\delta_0$. Define the positive
renewal measure
\begin{equation}\label{eq:renewal-measure}
  \mu_0=\frac12\sum_{n\geq0}u_0^{*n}
       =\frac12\delta_0+\frac12r(x)\one_{(0,\infty)}(x)\,dx,
  \qquad r=\sum_{n\geq1}u_0^{*n}.
\end{equation}
The following estimates require only a positive integral operator on
$[0,1]$.

\begin{lemma}\label{lem:renewal}
The measure $\mu_0$ is locally finite. Set
\[
  \rho=1-e^{-1},\qquad A_0=\frac{e-1}{2}.
\]
For almost every $x>0$,
\begin{equation}\label{eq:renewal-density-estimate}
  1\leq r(x)\leq e,
  \qquad |r(x)-2|\leq(e-1)\rho^{\lfloor x\rfloor}.
\end{equation}
In particular,
\begin{equation}\label{eq:eta-definition}
  \eta=\mu_0-H(x)\,dx
      =\frac12\delta_0+h(x)\one_{(0,\infty)}(x)\,dx,
  \qquad h(x)=\frac{r(x)}2-1,
\end{equation}
is a finite signed measure, and
\begin{equation}\label{eq:h-exponential}
  |h(x)|\leq A_0\rho^{\lfloor x\rfloor}\qquad(x>0\text{ a.e.}).
\end{equation}
It has finite absolute moments of every order and total mass $1/3$.
For $\operatorname{Re}z>0$, the Laplace transform of $\mu_0$ is
\begin{equation}\label{eq:renewal-Laplace}
  M_0(z):=\int_{[0,\infty)}e^{-zx}\,d\mu_0(x)
       =\frac{z}{2(z-1+e^{-z})}
       =\frac1z+\frac13+\frac{z}{36}+O(z^2)
       \quad(z\longrightarrow0).
\end{equation}
Moreover, with
\begin{equation}\label{eq:D0-definition}
  D_0(x):=\eta([0,x])=\mu_0([0,x])-x\qquad(x\geq0),
\end{equation}
one has
\begin{equation}\label{eq:D0-tail}
  \left|D_0(x)-\frac13\right|
     \leq\frac{A_0}{1-\rho}\rho^{\lfloor x\rfloor}.
\end{equation}
The only atom of $\mu_0$ is its atom of mass $1/2$ at zero.
\end{lemma}

\begin{proof}
For $x>0$ and $n\geq1$, comparison with convolutions of $H$ gives
\[
  0\leq u_0^{*n}(x)\leq\frac{x^{n-1}}{(n-1)!}.
\]
Thus the density series converges locally and defines a locally finite
measure. If $0<x<1$, the upper constraints in the convolution integrals
are inactive, so
\begin{equation}\label{eq:renewal-first-block}
  r(x)=e^x\qquad(0<x<1).
\end{equation}
The renewal equation $r=u_0+u_0*r$ yields
\begin{equation}\label{eq:renewal-equation}
  r(x)=\int_{x-1}^{x}r(t)\,dt\qquad(x>1).
\end{equation}
In particular $r(1-)=e$ and $r(1+)=e-1$. This is a jump of the density,
not an atom of the measure. Equation~\eqref{eq:renewal-equation} gives
continuity on $(1,\infty)$, including the later integer points.

For $k\geq0$, put $g_k(t)=r(k+t)$ for $0<t<1$. Writing
$f=g_{k+1}$ in \eqref{eq:renewal-equation}, we obtain
\[
  f(s)=\int_s^1g_k(t)\,dt+\int_0^sf(t)\,dt.
\]
Solving this Volterra equation gives $g_{k+1}=\mathcal A g_k$, where
\begin{equation}\label{eq:renewal-Markov-operator}
  (\mathcal A g)(s)
    =e^s\int_0^1g(t)\,dt-\int_0^se^{s-t}g(t)\,dt
    =\int_0^1a(s,t)g(t)\,dt,
  \qquad
  a(s,t)=e^s\bigl(1-\one_{\{t\leq s\}}e^{-t}\bigr).
\end{equation}
The kernel is nonnegative and has row integral one. It also satisfies
\[
  a(s,t)\geq1-e^{-t},
  \qquad \int_0^1(1-e^{-t})\,dt=e^{-1}.
\]
Subtracting this common part of every row shows that
\begin{equation}\label{eq:renewal-oscillation}
  \operatorname{osc}_{\mathrm{ess}}(\mathcal A g)
    \leq\rho\operatorname{osc}_{\mathrm{ess}}(g).
\end{equation}
Indeed, the remaining row is a nonnegative measure of mass $\rho$,
whose integral against $g$ lies between $\rho$ times the essential
infimum and $\rho$ times the essential supremum of $g$.

The probability measure $2t\,dt$ is invariant, since
\[
  \int_0^1 2s\,a(s,t)\,ds
   =2\int_0^1s e^s\,ds-2e^{-t}\int_t^1s e^s\,ds
   =2t.
\]
As $g_0(t)=e^t$ and $\int_0^1 2t e^t\,dt=2$, every $g_k$ has
mean two with respect to this measure. That mean lies between its
essential infimum and supremum. Iterating
\eqref{eq:renewal-oscillation} therefore proves the second inequality
in \eqref{eq:renewal-density-estimate}. Positivity and row normalization
also preserve the bounds $1\leq g_0\leq e$, proving the first one.
This argument starts the second block with right limit $e-1$ and does
not assume continuity at the jump at one.

The assertions about $\eta$ and its absolute moments follow from
\eqref{eq:h-exponential}. For $\operatorname{Re}z>0$, the Laplace
transform of $u_0$ is $(1-e^{-z})/z$ and has absolute value less than one.
Summing the geometric series in \eqref{eq:renewal-measure} gives
\eqref{eq:renewal-Laplace}; its expansion follows by expanding $e^{-z}$.
Since $\eta$ is finite and exponentially integrable, dominated
convergence applied to
\[
  \int e^{-zx}\,d\eta(x)=M_0(z)-\frac1z
\]
gives $\eta(\R)=1/3$. Finally,
$D_0(x)-1/3=-\int_x^\infty h(t)\,dt$, and summation over unit intervals
gives \eqref{eq:D0-tail}. All summands of
\eqref{eq:renewal-measure} with $n\geq1$ have densities, so no further
atoms occur.
\end{proof}

When \eqref{eq:renewal-Laplace} is used at purely imaginary arguments,
$M_0(z)-1/z$ is the continuous Fourier transform of the finite measure
$\eta$, including its removable value at zero. Expressions such as
$M_0(-z)$ outside the half-plane of convergence refer to this
continuation, not to a divergent positive-measure Laplace integral.

\section{The triangular window and finite strong systems}
\label{sec:triangular}

We now use the renewal measure of the preceding section
to construct explicit deterministic strong WT witnesses.
The starting point is a decreasing triangular window
whose convolution with the renewal measure is the
indicator of the positive half-line. This identity
produces an exact coverage profile. By controlling its
boundary energy and performing a finite truncation and
repair, we obtain admissible witnesses approaching the
sharp constant.

Take
\begin{equation}\label{eq:triangular-window}
  w_0(x)=2(1-x)\one_{[0,1]}(x).
\end{equation}
It is nonnegative, has mass one, and satisfies
\begin{equation}\label{eq:triangular-window-moments}
  \norm{w_0}_2^2=\frac43,
  \qquad \int_\R xw_0(x)\,dx=\frac13.
\end{equation}
Writing $\widetilde f(x)=f(-x)$, its autocorrelation is
\begin{equation}\label{eq:triangular-kernel}
  K_0(x)=(w_0*\widetilde w_0)(x)
    =\begin{cases}
      \displaystyle\frac43-2|x|+\frac23|x|^3,&|x|\leq1,\\[2pt]
      0,&|x|>1.
    \end{cases}
  \qquad
  \int_\R |x|K_0(x)\,dx=\frac4{15}.
\end{equation}

\begin{lemma}\label{lem:boundary-profiles}
Let $\mu_0^-$ be the reflection of $\mu_0$, and define
\[
  L=\widetilde w_0*\mu_0,
  \qquad R=\widetilde w_0*\mu_0^-.
\]
These are bounded nonnegative profiles satisfying
\begin{equation}\label{eq:triangular-profile-potentials}
  R=\one_{(-\infty,0)},
  \qquad w_0*L=K_0*\mu_0=q:=\widetilde w_0*H,
\end{equation}
where the continuous potential $q$ is
\begin{equation}\label{eq:triangular-q}
  q(x)=\begin{cases}
    0,&x\leq-1,\\
    (1+x)^2,&-1<x<0,\\
    1,&x\geq0.
  \end{cases}
\end{equation}
In particular, $w_0*L=1$ on $[0,\infty)$ and $w_0*R=1$ on
$(-\infty,0]$. The profile $L$ has the almost-everywhere formula
\begin{equation}\label{eq:triangular-L}
  L(x)=\begin{cases}
    0,&x<-1,\\
    e^{1+x}-1,&-1<x<0,\\
    \displaystyle\int_0^1(1-t)r(x+t)\,dt,&x>0,
  \end{cases}
\end{equation}
and, for almost every $x>0$,
\begin{equation}\label{eq:triangular-L-tail}
  |L(x)-1|\leq A_0\rho^{\lfloor x\rfloor}.
\end{equation}
Its signed boundary cost is
\begin{equation}\label{eq:triangular-boundary-cost}
  \int_\R\bigl(L(x)^2-H(x)\bigr)\,dx=\frac23,
  \qquad
  \int_\R\bigl(R(x)^2-\one_{(-\infty,0)}(x)\bigr)\,dx=0.
\end{equation}
Both integrands in \eqref{eq:triangular-boundary-cost} are absolutely
integrable.
\end{lemma}

\begin{proof}
The identity $w_0=2H*(\delta_0-u_0)$ holds almost everywhere. Telescoping
the finite partial sums of \eqref{eq:renewal-measure} gives
\[
  w_0*\left(\frac12\sum_{n=0}^Nu_0^{*n}\right)
       =H-H*u_0^{*(N+1)}.
\]
For fixed $x>0$ the last term is at most $x^{N+1}/(N+1)!$; for $x<0$
it vanishes. Monotone convergence thus yields
\begin{equation}\label{eq:triangular-renewal-inverse}
  w_0*\mu_0=H\quad\text{almost everywhere}.
\end{equation}
Reflection and convolution with $\widetilde w_0$ prove
\eqref{eq:triangular-profile-potentials}. The potential $K_0*\mu_0$ is
continuous, because $K_0$ is continuous and compactly supported and
$\mu_0$ is locally finite. Its equality to $q$ therefore holds
everywhere, including at the atom of $\mu_0$ at zero. The right
coverage identity follows either directly from $R=\one_{(-\infty,0)}$
and the support of $w_0$, or by continuity at zero.

For $-1<x<0$, the atom of $\mu_0$ contributes $1+x$ to $L(x)$, and
the density contributes
\[
  \int_0^{1+x}(1+x-y)e^y\,dy=e^{1+x}-1-(1+x).
\]
For $x>0$ only the density contributes, giving the last line of
\eqref{eq:triangular-L}. Lemma~\ref{lem:renewal} now proves
\eqref{eq:triangular-L-tail}. Notice the distinct one-sided limits
\[
  L(0-)=e-1,\qquad L(0+)=e-2.
\]
The value at zero is immaterial to the profile integrals and to
coverage by $w_0$; it is the continuous potential $K_0*\mu_0$, not a
chosen representative of $L$, that is evaluated at the atom.

It remains to compute the energy. Set
\[
 u=L-q=\widetilde w_0*\eta.
\]
The measure $\eta$ is finite, so $u\in L^1(\R)\cap L^2(\R)$.
The renewal identity gives
\[
 w_0*\eta=H-w_0*H=(1-x)^2\one_{(0,1)}(x).
\]
Since $w_0$ and $\widetilde w_0$ have the same Fourier modulus,
Plancherel yields
\begin{equation}\label{eq:triangular-u-energy}
 \norm{u}_2^2=\norm{w_0*\eta}_2^2
 =\int_0^1(1-x)^4\,dx=\frac15.
\end{equation}
Put $F_K=H*K_0$ and $U=w_0*u=q-F_K$.

All of the following integrals are justified by the exponential tail.
Adjointness and $U(x)=1-F_K(x)$ for $x>0$ give
\[
  \int_\R q(x)u(x)\,dx
    =\int_0^\infty U(x)\,dx
    =\frac12\int_\R |x|K_0(x)\,dx=\frac2{15}.
\]
Also $\int_\R(q^2-H)=1/5$. Hence
\[
  \int_\R(L^2-H)
     =\norm{u}_2^2+2\int_\R qu+\int_\R(q^2-H)
     =\frac15+\frac4{15}+\frac15=\frac23.
\]
The assertion for $R$ is immediate from
\eqref{eq:triangular-profile-potentials}.
\end{proof}

\begin{proposition}\label{prop:finite-strong}
For every integer $T\geq2$, set
\begin{equation}\label{eq:finite-strong-alpha}
  \widehat\alpha_T
    =\frac23+e(e-1)\rho^{T-1}.
\end{equation}
There is a deterministic strong WT system with parameters
\begin{equation}\label{eq:finite-strong-triple}
  \left(T+1,\widehat\alpha_T,\frac43\right).
\end{equation}
In particular,
\begin{equation}\label{eq:rational-strong-triple}
  \left(31,\frac{16667}{25000},\frac43\right)
\end{equation}
is a strong WT triple. The values $2\sqrt{\alpha\beta}$ associated with the
triples in~\eqref{eq:finite-strong-triple} converge to $\qt$.
\end{proposition}

\begin{proof}
First repair the left profile by setting
\begin{equation}\label{eq:finite-profile-repair}
  \overline L_T(y)=\begin{cases}
    L(y),&y<T-1,\\
    \max\{L(y),1\},&T-1\leq y<T,\\
    1,&y\geq T.
  \end{cases}
\end{equation}
For $0<x<T$, the causal window $w_0$ samples only arguments $y\leq x<T$,
where the repair only raises the original profile. For $x\geq T$, all
sampled arguments belong to $[x-1,x]\subset[T-1,\infty)$, where
$\overline L_T\geq1$. Thus
\begin{equation}\label{eq:finite-repair-coverage}
  w_0*\overline L_T\geq1\qquad\text{on }(0,\infty).
\end{equation}
The use of the full strip $[T-1,T)$ ensures coverage throughout the
transition region as well.

Define the actual signed cost
\[
  a_T=\int_{-1}^T\overline L_T(y)^2\,dy-T.
\]
By Lemma~\ref{lem:boundary-profiles},
\[
  a_T-\frac23
    =\int_{T-1}^T\bigl(\max\{L,1\}^2-L^2\bigr)
       +\int_T^\infty(1-L^2).
\]
On the repaired part of the first strip, $0\leq L<1$ and
$1-L^2\leq2(1-L)$. On the tail, the one-sided bound
$1-L^2\leq2(1-L)_+\leq2|L-1|$ suffices. Summing
\eqref{eq:triangular-L-tail} over unit intervals gives
\[
 a_T-\frac23
 \leq2A_0\rho^{T-1}+\frac{2A_0\rho^T}{1-\rho}
 =e(e-1)\rho^{T-1}.
\]
In particular $a_T\leq\widehat\alpha_T$.

To obtain exactly the support and plateau in the original strong
definition, put
\begin{equation}\label{eq:shifted-strong-window}
  w_T(x)=w_0(x-T)
        =2(T+1-x)\one_{[T,T+1]}(x).
\end{equation}
For every real $\sigma\geq2(T+1)$, take the single deterministic table
\begin{equation}\label{eq:shifted-strong-table}
  t_{T,\sigma}(y)
    =\overline L_T(y+T)\one_{\{y+T\leq\sigma\}}.
\end{equation}
The window has mass one, support in $[0,T+1]$, and squared norm $4/3$.
The table is bounded and nonnegative, and its support is contained in
\[
  [-T-1,\sigma-T]\subset[-(T+1),\sigma].
\]
For $0<y<\sigma-(T+1)$, one has $T<y+T<\sigma$, so the table equals one
on the required plateau. For $0<x<\sigma$, changing variables from the
window argument $T+z$ to $z\in[0,1]$ gives
\[
  (w_T*t_{T,\sigma})(x)
    =\int_0^1w_0(z)\overline L_T(x-z)
         \one_{\{x-z\leq\sigma\}}\,dz
    =(w_0*\overline L_T)(x)\geq1.
\]
The cutoff removes no sampled value. Finally, since $\sigma>T$,
\[
  \norm{t_{T,\sigma}}_2^2
     =\int_{-1}^{\sigma}\overline L_T(z)^2\,dz
     =\sigma+a_T\leq\sigma+\widehat\alpha_T.
\]
This proves \eqref{eq:finite-strong-triple} for every required length.
The declared parameter $\widehat\alpha_T$ is positive and converges to
$2/3$, so
\[
  \lim_{T\to\infty}2\sqrt{\frac43\widehat\alpha_T}
       =\frac{4\sqrt2}{3}=\qt.
\]

For the rational example, take $T=30$. The elementary estimate
$e<11/4$ follows by summing its series through $n=3$ and bounding the
remaining tail by $(1/24)/(1-1/5)=5/96$. Hence
\[
 \widehat\alpha_{30}-\frac23
 =e(e-1)\rho^{29}
 <\frac{77}{16}\left(\frac7{11}\right)^{29}
 <\frac1{75000}.
\]
The last inequality is an exact rational comparison. Since
$2/3+1/75000=16667/25000$, enlarging the energy parameter gives
\eqref{eq:rational-strong-triple}. The triple parameters are rational;
the witness functions involve exponentials.
\end{proof}

Although the renewal measure has unbounded support,
the witnesses obtained in Proposition~\ref{prop:finite-strong}
are genuinely finite: for every fixed $T$, the window
and table are bounded and compactly supported, and
all the conditions of Definition~\ref{def:WT} are satisfied.
The limit $T\to\infty$ is used only to approach the
optimal constant.

\begin{lemma}\label{lem:aux-tables}
For every real $s>0$, the auxiliary table
\begin{equation}\label{eq:auxiliary-triangular-table}
  t_s(x)=L(x)\one_{\{x<s\}}
\end{equation}
is bounded, nonnegative and supported in $[-1,s]$. It satisfies
\begin{equation}\label{eq:auxiliary-triangular-coverage}
  (w_0*t_s)(x)=1\qquad(0\leq x\leq s)
\end{equation}
and the explicit energy bound
\begin{equation}\label{eq:auxiliary-triangular-energy}
  \norm{t_s}_2^2
      \leq s+\frac23+8\left(\frac23\right)^{\lfloor s\rfloor}.
\end{equation}
\end{lemma}

\begin{proof}
For $0<x<s$, all arguments $x-y$ sampled by the causal window
$w_0(y)$ satisfy $x-y<s$. Thus truncation does not change the convolution,
and Lemma~\ref{lem:boundary-profiles} gives $w_0*t_s=1$ there. The
convolution of the two $L^2$ functions is continuous, so the equality
extends to both endpoints.

The exact boundary cost gives
\[
  \norm{t_s}_2^2
    =s+\frac23-\int_s^\infty\bigl(L(x)^2-1\bigr)\,dx.
\]
With $k=\lfloor s\rfloor\geq0$, the tail estimate implies
\[
  \norm{t_s}_2^2
    \leq s+\frac23
       +\frac{2A_0}{1-\rho}\rho^k
       +\frac{A_0^2}{1-\rho^2}\rho^{2k}.
\]
Since $e<3$, we have $\rho<2/3$, $A_0<1$,
$2A_0/(1-\rho)<6$, and $A_0^2/(1-\rho^2)<9/5$. Their sum is less than
$8$, which proves \eqref{eq:auxiliary-triangular-energy} uniformly for
all real $s>0$.
\end{proof}

The auxiliary tables need not have the plateau in the strong definition.
Proposition~\ref{prop:finite-strong} supplies that plateau when an
original finite strong system is required; Lemma~\ref{lem:aux-tables}
supplies an explicit table and energy bound at every prescribed length.

\section{A universal dual certificate}\label{sec:dual}

We retain the renewal measure and notation of Lemma~\ref{lem:renewal}:
\begin{align*}
  \eta&=\mu_0-H\,dx
      =\frac12\delta_0+h(x)\one_{(0,\infty)}(x)\,dx,\\
  D_0(x)&=\eta([0,x])=\mu_0([0,x])-x \quad (x\geq0).
\end{align*}
In particular, $h\geq-1/2$, $\eta$ has finite total variation,
$\eta(\R)=1/3$, and $D_0(x)-1/3$ decays exponentially as $x\to\infty$.
A tilde denotes reflection about the origin, for functions or measures.
The certificate below will use positivity of the mean autocorrelation
kernel, but will not require the individual windows or tables to be
nonnegative.

\subsection{An identity between finite Fourier transforms}

\begin{lemma}\label{dual:autocorrelation}
The finite signed measure $\eta*\widetilde\eta$ has the form
\begin{equation}\label{dual:ell-density}
  \eta*\widetilde\eta=\frac14\delta_0+\ell_0(x)\,dx,
  \qquad
  \ell_0(x)=\frac12h(x)
       +\int_0^\infty h(y+x)h(y)\,dy \quad (x>0),
\end{equation}
where $\ell_0$ is extended evenly. Its density is integrable and
exponentially decaying. Moreover, for almost every $x>0$,
\begin{equation}\label{dual:ell-explicit}
  \ell_0(x)=\frac{x}{2}+D_0(x)-\frac23
                -\frac12\mu_0([0,x-1]),
\end{equation}
where the last term is interpreted as zero when $0<x<1$.
Consequently, for almost every $x\in\R$,
\begin{equation}\label{dual:pointwise-certificate}
  |x|+2D_0(|x|)-2\ell_0(x)
     =\frac43+\mu_0([0,|x|-1])\geq\frac43,
\end{equation}
with the same zero convention when $|x|<1$.
\end{lemma}

\begin{proof}
Expanding the convolution of
$\eta=\frac12\delta_0+h\one_{(0,\infty)}\,dx$ with its reflection gives
\eqref{dual:ell-density}. The exponential bound on $h$ from
Lemma~\ref{lem:renewal} also gives the asserted integrability and decay
of this density.

Define $\ell(x)$ for $x>0$ by the right-hand side of
\eqref{dual:ell-explicit}, and extend it evenly. For $x>1$ we can rewrite
this candidate as
\[
  \ell(x)=D_0(x)-\frac12D_0(x-1)-\frac16.
\]
It is therefore exponentially decaying and belongs to $L^1(\R)$.
Values at $x=0$ or $x=1$ are immaterial to the density identity.

For $\operatorname{Re}s>0$, recall
\[
  M_0(s)=\frac{s}{2(s-1+e^{-s})},
  \qquad
  E_0(s)=\int_{[0,\infty)}e^{-sx}\,\eta(dx)
        =M_0(s)-\frac1s.
\]
The one-sided Laplace transform of $\ell$ is
\begin{align}
  L_\ell(s)
    &:=\int_0^\infty e^{-sx}\ell(x)\,dx \notag\\
    &=\frac1{2s^2}+\frac{E_0(s)}s-\frac2{3s}
                         -\frac{e^{-s}M_0(s)}{2s} \notag\\
    &=-\frac1{2s^2}
        +\frac{(1-e^{-s}/2)M_0(s)}s-\frac2{3s}.
       \label{dual:ell-Laplace}
\end{align}
Here, for example, the cumulative-measure identities used in the second
line are
\[
  \int_0^\infty e^{-sx}D_0(x)\,dx=\frac{E_0(s)}s,
  \qquad
  \int_1^\infty e^{-sx}\mu_0([0,x-1])\,dx
      =\frac{e^{-s}M_0(s)}s.
\]
They follow by Fubini; the signed integral involving $\eta$ is absolutely
convergent because $\eta$ has finite total variation.

We next take $s=i\xi$, where $\xi\in\R\setminus\{0\}$.
On this line, $M_0(s)$ and $M_0(-s)$ mean the explicit boundary values
of the rational-exponential expression displayed above. They are not
improper Fourier integrals of the infinite measure $\mu_0$.
These boundary values are finite: if
\[
  a_0(s)=\int_0^1e^{-sx}\,dx=\frac{1-e^{-s}}s,
\]
then $|a_0(i\xi)|<1$ for $\xi\ne0$, since the phase
$e^{-i\xi x}$ is not constant almost everywhere on $[0,1]$.
Thus the denominator of $M_0(i\xi)=1/[2(1-a_0(i\xi))]$ does not vanish.
The transforms $E_0$ and $L_\ell$ have continuous boundary values because
they are transforms of a finite measure and an integrable function,
respectively. Consequently \eqref{dual:ell-Laplace} is valid at the
nonzero imaginary values under consideration, by passage to the boundary.

Set
\[
  \mathsf A=s-1+e^{-s},\qquad
  \mathsf C=s+1-e^s.
\]
Then $M_0(s)=s/(2\mathsf A)$ and $M_0(-s)=s/(2\mathsf C)$.
Direct multiplication gives
\[
  \mathsf A\mathsf C-e^{-s}\mathsf C+e^s\mathsf A=s^2,
\]
and hence
\begin{equation}\label{dual:transform-product}
  M_0(s)M_0(-s)
    =\frac14+
       \frac{-e^{-s}M_0(s)+e^sM_0(-s)}{2s}.
\end{equation}
Since $E_0(-s)=M_0(-s)+1/s$, it follows that
\begin{align*}
  E_0(s)E_0(-s)
    &=M_0(s)M_0(-s)+\frac{M_0(s)-M_0(-s)}s-\frac1{s^2}\\
    &=\frac14+L_\ell(s)+L_\ell(-s),
\end{align*}
where the last equality uses \eqref{dual:ell-Laplace} and
\eqref{dual:transform-product}.

With the convention
$\widehat\sigma(\xi)=\int e^{-i\xi x}\,\sigma(dx)$, this proves
\begin{equation}\label{dual:finite-Fourier}
  \widehat{\eta*\widetilde\eta}(\xi)
     =\widehat{\tfrac14\delta_0+\ell(x)\,dx}(\xi)
       \qquad (\xi\ne0).
\end{equation}
Both sides are ordinary Fourier transforms of finite signed measures.
They agree also at zero by continuity.
\needspace{7\baselineskip}
As an explicit check at zero frequency, the small-$s$ expansion in Lemma~\ref{lem:renewal} and
formula~\eqref{dual:ell-Laplace} give
$\eta(\R)=1/3$ and $\int_0^\infty\ell(x)\,dx=-5/72$.
Since $\ell$ is even, the total masses agree:
\[
 \frac14+\int_\R\ell(x)\,dx
 =\frac14-\frac5{36}=\frac19=\eta(\R)^2.
\]
Uniqueness of the Fourier
transform of a finite measure gives $\ell=\ell_0$ almost everywhere,
which proves \eqref{dual:ell-explicit}. Rearranging that identity yields
\eqref{dual:pointwise-certificate}. In particular, no product of Fourier
distributions is involved in this argument.
\end{proof}

\subsection{The kernel certificate}

Let $K$ be a continuous, even, nonnegative, positive-definite kernel
such that
\[
  \int_\R K(x)\,dx=1,\qquad B=K(0)<\infty,
  \qquad M_K=\int_\R |x|K(x)\,dx<\infty.
\]
For $y\geq0$, and for finite signed measures $\sigma,\tau$, put
\begin{align*}
  d_K(y)&=\int_y^\infty K(x)\,dx,\\
  I_K(\sigma,\tau)&=\iint K(x-y)\,\sigma(dx)\tau(dy),
  \qquad I_K(\sigma)=I_K(\sigma,\sigma).
\end{align*}
Positive definiteness gives $|K(x)|\leq B$, so these energies are
well-defined. We also set
\[
  p_K=\int_{[0,\infty)}d_K(y)\,\eta(dy).
\]
The function $d_K$ is bounded by $1/2$, and thus $p_K$ is finite.

\begin{proposition}\label{dual:kernel-certificate}
The kernel $K$ satisfies the exact identity
\begin{equation}\label{dual:kernel-identity}
  M_K+4p_K-2I_K(\eta)+\frac B2
    =\frac43+
       \int_{|x|>1}K(x)\mu_0([0,|x|-1])\,dx
    \geq\frac43.
\end{equation}
\end{proposition}

\begin{proof}
Fubini and \eqref{dual:ell-density} give, respectively,
\[
  p_K=\int_0^\infty K(x)D_0(x)\,dx,
  \qquad
  I_K(\eta)=\frac B4+\int_\R K(x)\ell_0(x)\,dx.
\]
For the first identity, absolute integrability follows from
$\int K=1$ and the finite total variation of $\eta$; for the second it
follows from boundedness of $K$ and finiteness of
$\eta*\widetilde\eta$. Multiplying
\eqref{dual:pointwise-certificate} by $K(x)$ and integrating now gives
\eqref{dual:kernel-identity}, using the evenness of $K$ and its unit
mass. The remaining integral is finite because
$\mu_0([0,R])=R+D_0(R)$ with $D_0$ bounded, and $K$ has a finite first
moment. Its sign follows from $K\geq0$ and $\mu_0\geq0$.
\end{proof}

An important feature of~\eqref{dual:kernel-identity}
is that its remainder is nonnegative for every
admissible kernel $K$, and vanishes whenever
$\supp K\subseteq[-1,1]$.
This exactness will be used in
Section~\ref{sec:symmetric} to compute the
boundary energy of the finite symmetric mixtures
before the coverage repair.

\subsection{A positive finite charge at each length}

For $T>0$, let $\eta_T$ be the restriction of $\eta$ to $[0,T]$,
and let $\eta_T^{\mathrm r}$ be its push-forward under $x\mapsto T-x$.
Write $H_T=\one_{[0,T]}\,dx$ and define
\[
  \nu_T=H_T+\eta_T+\eta_T^{\mathrm r}.
\]
The explicit form of this measure is
\begin{equation}\label{dual:nu-positive}
  \nu_T=\frac12\delta_0+\frac12\delta_T
       +\bigl[1+h(x)+h(T-x)\bigr]\one_{(0,T)}(x)\,dx.
\end{equation}
Since $h\geq-1/2$, the charge $\nu_T$ is nonnegative and supported in
$[0,T]$. Its mass satisfies
\begin{equation}\label{dual:nu-mass}
  \nu_T([0,T])=T+2D_0(T)=T+\frac23+o(1).
\end{equation}

\begin{lemma}\label{dual:charge-limit}
For every kernel $K$ satisfying the hypotheses above,
\begin{equation}\label{dual:charge-dual-limit}
  \lim_{T\to\infty}
     \bigl(2\nu_T([0,T])-I_K(\nu_T)-T\bigr)
       =M_K+4p_K-2I_K(\eta).
\end{equation}
\end{lemma}

\begin{proof}
We first note that $K(x)\to0$ as $|x|\to\infty$.
Indeed, Cauchy--Schwarz for the positive semidefinite form associated
with $K$ gives
\[
  |K(x+t)-K(x)|^2\leq2B\bigl(B-K(t)\bigr).
\]
Continuity at zero therefore implies uniform continuity. Since
$K\in L^1(\R)$, uniform continuity implies the asserted decay.

Put
$M_{K,T}=\int_\R\min\{T,|x|\}K(x)\,dx$. Then
\begin{align*}
  I_K(H_T)
    &=\int_\R(T-|x|)_+K(x)\,dx\\
    &=T-M_{K,T}=T-M_K+o(1).
\end{align*}
For $0\leq y\leq T$, evenness and unit mass give
\[
  \int_0^T K(x-y)\,dx=1-d_K(y)-d_K(T-y).
\]
It follows that
\begin{align*}
  I_K(H_T,\eta_T)
    &=\int_{[0,T]}
        \bigl[1-d_K(y)-d_K(T-y)\bigr]\,\eta(dy)\\
    &\longrightarrow \frac13-p_K.
\end{align*}
To justify the limit, integrate against the finite measure $|\eta|$:
$\one_{[0,T]}(y)d_K(T-y)\to0$ for each fixed $y\geq0$, and it is
bounded by $1/2$. The other two terms converge by the same dominated
convergence argument. Reflection about $T/2$ leaves $H_T$ invariant,
so $I_K(H_T,\eta_T^{\mathrm r})=I_K(H_T,\eta_T)$.

The convergence $\eta_T\to\eta$ in total variation and boundedness of
$K$ imply
\[
  I_K(\eta_T)\longrightarrow I_K(\eta),
  \qquad I_K(\eta_T^{\mathrm r})=I_K(\eta_T).
\]
Finally,
\[
  I_K(\eta_T,\eta_T^{\mathrm r})
    =\int_{[0,T]}\int_{[0,T]}K(T-x-y)\,\eta(dx)\eta(dy)
      \longrightarrow0.
\]
For fixed $x,y$, the integrand tends to zero, and its absolute value is
at most $B$. Dominated convergence with respect to
$|\eta|\otimes|\eta|$ therefore proves the last limit, including the
restriction indicators. In particular, this is a limit of ordinary
finite-measure integrals.

Expanding $I_K(\nu_T)$ and combining these limits yields
\begin{equation}\label{dual:charge-energy-expansion}
  I_K(\nu_T)
    =T-M_K+4\left(\frac13-p_K\right)
                       +2I_K(\eta)+o(1).
\end{equation}
Together with \eqref{dual:nu-mass}, this proves
\eqref{dual:charge-dual-limit}.
\end{proof}

\subsection{Application to the full WT class}

\begin{proposition}\label{prop:wt-lower}
Every WT triple $(v,\alpha,\beta)$, including a triple with signed
windows or tables, satisfies
\[
  \alpha\beta\geq\frac89,
  \qquad 2\sqrt{\alpha\beta}\geq\frac{4\sqrt2}{3}=\qt.
\]
More precisely, for the window law in any such witness, with
$B=\E[\norm{w}_2^2]$, one has
\begin{equation}\label{dual:linear-WT-bound}
  \alpha+\frac B2\geq\frac43,
  \qquad \alpha+\frac\beta2\geq\frac43.
\end{equation}
\end{proposition}

\begin{proof}
Let $(w,t)$ be a finite WT witness at length $\sigma\geq2v$, and put
\[
  K=\E[w*\widetilde w],
  \qquad B=K(0)=\E[\norm{w}_2^2]\leq\beta.
\]
This kernel is continuous, even, positive definite, and compactly
supported. Nonnegativity of $K$ is part of the WT definition.
The atomwise normalization $\int w=1$ gives
\[
  \int_\R K(x)\,dx
     =\E\left[\left(\int_\R w(x)\,dx\right)^2\right]=1.
\]
Thus $K$ has all the properties required by
Proposition~\ref{dual:kernel-certificate} and
Lemma~\ref{dual:charge-limit}. These assertions do not require
pointwise positivity of $w$.

By the prolongation operation in Lemma~\ref{lem:WT-operations}, the
same window law has tables $t_T$ for every $T\geq\sigma$ with
\[
  \E[(w*t_T)(x)]\geq1 \quad (0\leq x\leq T),
  \qquad \E[\norm{t_T}_2^2]\leq T+\alpha.
\]
The coverage at the endpoints follows by continuity of the convolutions
of $L^2$ functions. Recall that prolongation keeps the original left
edge, translates the original right edge by $T-\sigma$, and fills the
additional middle interval with the constant one. The left check on
$[0,v]$ is unchanged; on $[v,T-v]$ the convolution is $\int w=1$;
and on $[T-v,T]$ it is the translated original right-edge convolution.
The assumption $\sigma\geq2v$ separates these checks. The increase in
table energy is exactly $T-\sigma$. This construction likewise uses no
sign condition on $w$ or $t$.

Work in the real Hilbert space
$\mathcal H=L^2(\Omega\times\R,\mathbb P\otimes dx)$ of the joint
finite probability space and the real line. For $x\in\R$ define
\[
  k_x(\omega,y)=w_\omega(x-y).
\]
Then
\[
  \norm{k_x}_{\mathcal H}^2=B,
  \qquad \ip{k_x}{k_y}_{\mathcal H}=K(x-y).
\]
The map $x\mapsto k_x$ is continuous into $\mathcal H$ by continuity
of translations in $L^2$. For any finite signed measure $\nu$, the
Bochner integral
\[
  \mathcal T^*\nu=\int_\R k_x\,\nu(dx)
                 =\widetilde w*\nu
\]
is well-defined, since its integrand has constant norm $\sqrt B$.
Fubini gives
\begin{align*}
  \norm{\mathcal T^*\nu}_{\mathcal H}^2&=I_K(\nu),\\
  \ip{t_T}{\mathcal T^*\nu}_{\mathcal H}
     &=\int_\R\E[(w*t_T)(x)]\,\nu(dx).
\end{align*}
Both identities are justified by finite total variation and
Cauchy--Schwarz; in particular, no absolute-value or sign assumption on
the window or table is suppressed in these pairings.

Apply this to the nonnegative charge $\nu_T$ from
\eqref{dual:nu-positive}. Since it is supported in $[0,T]$, coverage
implies
\[
  \ip{t_T}{\mathcal T^*\nu_T}_{\mathcal H}\geq\nu_T([0,T]).
\]
Expanding a nonnegative square now gives
\begin{align*}
  T+\alpha
    &\geq\norm{t_T}_{\mathcal H}^2\\
    &\geq2\ip{t_T}{\mathcal T^*\nu_T}_{\mathcal H}
                    -\norm{\mathcal T^*\nu_T}_{\mathcal H}^2\\
    &\geq2\nu_T([0,T])-I_K(\nu_T).
\end{align*}
Letting $T\to\infty$ and applying
Lemma~\ref{dual:charge-limit}, we obtain
\[
  \alpha\geq M_K+4p_K-2I_K(\eta).
\]
The kernel certificate \eqref{dual:kernel-identity} consequently yields
$\alpha+B/2\geq4/3$. Since $B\leq\beta$, this proves
\eqref{dual:linear-WT-bound}.

For every $\tau>0$, the dilation in
Lemma~\ref{lem:WT-operations} takes the witness to
\[
  w_\tau(x)=\tau w(\tau x),\qquad t_\tau(x)=t(\tau x),
\]
with parameters $(v/\tau,\alpha/\tau,\beta\tau)$. Applying
\eqref{dual:linear-WT-bound} to each of these witnesses gives
\[
  \frac\alpha\tau+\frac{\beta\tau}{2}\geq\frac43
       \qquad(\tau>0).
\]
The minimum of the left side is $\sqrt{2\alpha\beta}$, attained at
$\tau=\sqrt{2\alpha/\beta}$. Thus
$\sqrt{2\alpha\beta}\geq4/3$, which is equivalent to
$\alpha\beta\geq8/9$ and proves the proposition.
\end{proof}

\begin{proof}[Proof of Theorem~\ref{thm:wt-sharp}]
Proposition~\ref{prop:wt-lower} bounds $2\sqrt{\alpha\beta}$ below by
$\qt$ throughout the full WT class, hence also in each of its strong
or deterministic subclasses. Proposition~\ref{prop:finite-strong}
provides a sequence of genuine finite deterministic strong witnesses
whose parameters satisfy $\alpha\beta\to8/9$. This sequence belongs
to all four classes in question. Therefore
\begin{align*}
  \inf_{\text{all WT}}2\sqrt{\alpha\beta}
    &=\inf_{\text{strong WT}}2\sqrt{\alpha\beta}\\
    &=\inf_{\text{deterministic WT}}2\sqrt{\alpha\beta}\\
    &=\inf_{\text{deterministic strong WT}}2\sqrt{\alpha\beta}
      =\qt.
\end{align*}
This conclusion identifies the infima; it does not assert that a finite
WT witness attains them.
\end{proof}

\section{Finite symmetric witnesses}\label{sec:symmetric}

The symmetric construction combines the renewal
measure used for the deterministic witnesses with
the universal dual certificate of
Section~\ref{sec:dual}. No new limiting class
of WT witnesses is needed. Retain $H$, $\mu_0$, $\eta$, $h$, and $K_0$
from Sections~\ref{sec:renewal}--\ref{sec:dual}, and put
\[
 \vartheta=\frac23,\qquad \kappa=\log(3/2).
\]
Lemma~\ref{lem:renewal}, with $A_0<1$ and $\rho<2/3$, gives
\begin{equation}\label{sym:h-bound}
 |h(x)|\leq\vartheta^{\lfloor x\rfloor}
       \leq\frac32\vartheta^x\qquad(x>0\text{ a.e.}).
\end{equation}
By Lemma~\ref{lem:boundary-profiles}, $K_0*\mu_0=1$ on $[0,\infty)$.
The exact identity of Proposition~\ref{dual:kernel-certificate} will
control the energy after a finite discretization of a symmetric
representation of $K_0$.

\subsection{An exact mixture and its finite discretizations}

For $0<a\le1$ define the centered uniform density
\[
g_a(x)=\frac1a\one_{[-a/2,a/2]}(x),\qquad
k_a(x)=(g_a*\widetilde g_a)(x)=\frac{(a-|x|)_+}{a^2}.
\]
Direct integration gives the key identity
\begin{equation}\label{sym:eq:mixture}
K_0(x)=\int_0^1 4a^3 k_a(x)\,da.
\end{equation}
For $0\le x\le1$ the right side is
$\int_x^1 4a(a-x)\,da=4/3-2x+2x^3/3$; both sides are even and vanish for $|x|>1$.
The mixing density $4a^3$ has mass one. This infinite mixture is only an intermediate identity, not a WT witness in the original finite-law sense.

For an integer $m\ge1$ put
\begin{equation}\label{sym:eq:discretization}
a_j=\frac jm,\qquad
\pi_j=\frac{j^4-(j-1)^4}{m^4}\quad(1\le j\le m),\qquad
K_m=\sum_{j=1}^m\pi_j k_{a_j},
\end{equation}
and set
\[
B_m=K_m(0)=\sum_j\frac{\pi_j}{a_j},\qquad
\varepsilon_m=\frac43-B_m.
\]
All probabilities and these energy parameters are rational.

\begin{lemma}\label{sym:lem:approximation}
One has
\begin{equation}\label{sym:eq:errors}
1\le B_m<\frac43,\qquad
0<\varepsilon_m\le\min\left\{\frac13,\frac2m\right\},\qquad
\norm{K_m-K_0}_\infty\le\varepsilon_m,\quad
\norm{K_m-K_0}_1\le2\varepsilon_m.
\end{equation}
\end{lemma}
\begin{proof}
Round each $a\in(0,1]$ upward to $a^{(m)}=\lceil ma\rceil/m$. Then $K_m$ is obtained from \eqref{sym:eq:mixture} by replacing $k_a$ by $k_{a^{(m)}}$; also $B_m=\int_0^1 4a^3/a^{(m)}\,da$.
For $a\le b$, the function $t\mapsto k_t(x)$ is continuous and piecewise differentiable, with $|\partial_t k_t(x)|\le t^{-2}$. Thus
\[
\norm{k_a-k_b}_\infty\le\frac1a-\frac1b.
\]
Integrate this inequality to obtain the uniform error bound. The $L^1$ bound follows from support in $[-1,1]$. Finally,
\[
0<\varepsilon_m
\le\frac1m\int_0^1\frac{4a^3}{a^2}\,da=\frac2m,
\]
and $1\le B_m<4/3$ gives $\varepsilon_m\le1/3$.
\end{proof}

\subsection{Repairing coverage with a uniformly small cost}

Define nonnegative half-line profiles
\[
L_{m,j}=g_{a_j}*\mu_0.
\]
They vanish below $-1/2$, are bounded for every fixed $m,j$, and tend to one exponentially at $+\infty$. Their mean coverage is
\[
\sum_j\pi_j(g_{a_j}*L_{m,j})=K_m*\mu_0.
\]

\begin{lemma}\label{sym:lem:deficit}
For every $x\ge0$,
\begin{equation}\label{sym:eq:deficit}
|(K_m*\mu_0)(x)-1|\le6\varepsilon_m\vartheta^x.
\end{equation}
\end{lemma}
\begin{proof}
Set $E_m=K_m-K_0$. It has integral zero and support in $[-1,1]$. On $0\le x\le1$, \eqref{eq:renewal-density-estimate}, \eqref{eq:triangular-profile-potentials}, and \eqref{sym:eq:errors} give
\[
|(E_m*\mu_0)(x)|\le\tfrac12\varepsilon_m+\tfrac e2\norm{E_m}_1
\le(e+\tfrac12)\varepsilon_m<\tfrac72\varepsilon_m
\le6\varepsilon_m\vartheta^x.
\]
For $x\ge1$, the atom contributes zero and the constant part of the density integrates to zero. Hence \eqref{sym:h-bound} gives
\[
|(E_m*\mu_0)(x)|
\le2\varepsilon_m\frac32\vartheta^{x-1}
=\frac92\varepsilon_m\vartheta^x
\le6\varepsilon_m\vartheta^x.
\]
\end{proof}

Let
\begin{equation}\label{sym:eq:repair}
\psi(x)=\vartheta^x\one_{[-1/2,\infty)}(x),\qquad
F_{m,j}=L_{m,j}+9\varepsilon_m\psi.
\end{equation}
For $x\ge0$, every point sampled by $g_{a_j}$ lies in $[x-1/2,x+1/2]$, so
\[
(g_{a_j}*\psi)(x)\ge\vartheta^{x+1/2}\ge\frac23\vartheta^x.
\]
Lemma~\ref{sym:lem:deficit} therefore implies
\begin{equation}\label{sym:eq:repaired-coverage}
\sum_j\pi_j(g_{a_j}*F_{m,j})(x)\ge1\qquad(x\ge0).
\end{equation}
Only mean coverage is asserted; the individual pairs need not cover separately.

\subsubsection{Exact raw energy from the dual certificate}

Write
\[
 Q_j=g_{a_j}*H,\qquad V_j=g_{a_j}*\eta,\qquad L_{m,j}=Q_j+V_j.
\]
Here $0\leq Q_j\leq1$, $Q_j^2-H$ has compact support, and convolution
with the finite signed measure $\eta$ gives $V_j\in L^1\cap L^2$, with
\[
 \norm{V_j}_1\leq\norm{\eta}_{\mathrm{TV}},\qquad
 \norm{V_j}_2\leq a_j^{-1/2}\norm{\eta}_{\mathrm{TV}}.
\]
Thus $(Q_j^2-H)+2Q_jV_j+V_j^2=L_{m,j}^2-H$ is absolutely
integrable; no difference of two infinite integrals is used.
For the mixed and quadratic terms, respectively, Fubini is justified by
\begin{align*}
 \iint Q_j(x)g_{a_j}(x-y)\,dx\,|\eta|(dy)
 &\leq\norm{\eta}_{\mathrm{TV}},\\
 \iint k_{a_j}(u-v)\,|\eta|(du)|\eta|(dv)
 &\leq a_j^{-1}\norm{\eta}_{\mathrm{TV}}^2.
\end{align*}
For the centered uniform window, $\int(Q_j^2-H)=-a_j/6$, whereas $\int|x|k_{a_j}(x)\,dx=a_j/3$. Consequently, with $M_m=M_{K_m}$ and $p_m=p_{K_m}$,
\[
\sum_j\pi_j\int(Q_j^2-H)=-\frac{M_m}{2},\qquad
\sum_j\pi_j\norm{V_j}_2^2=I_{K_m}(\eta).
\]
Adjointness, followed by integration on the positive half-line, gives
\[
\sum_j\pi_j\int Q_jV_j
=\int_0^\infty(K_m*\eta)(x)\,dx
=\eta(\R)-p_m=\frac13-p_m.
\]
Fubini is justified by the finite total variation of $\eta$ and the integrability of $K_m$. Thus the raw two-edge cost equals
\begin{align}
2\sum_j\pi_j\int(L_{m,j}^2-H)
&=-M_m+\frac43-4p_m+2I_{K_m}(\eta)\notag\\
&=\frac{B_m}{2},\label{sym:eq:raw-energy}
\end{align}
where the final step is \eqref{dual:kernel-identity} and $\supp K_m\subseteq[-1,1]$.

\subsubsection{Explicit bounds on the repair}

From \eqref{eq:renewal-density-estimate}, for every $x$,
\[
\sum_j\pi_j L_{m,j}(x)\le\frac{B_m}{2}+\frac e2<\frac52.
\]
Moreover $\kappa>2/5$ and $\vartheta^{-1/2}<5/4$, whence
\[
\norm{\psi}_1=\frac{\vartheta^{-1/2}}\kappa<4,\qquad
\norm{\psi}_2^2=\frac{\vartheta^{-1}}{2\kappa}<2.
\]
Expansion of \eqref{sym:eq:repair}, using $\varepsilon_m\le1/3$, yields
\begin{align}
2\sum_j\pi_j\int(F_{m,j}^2-H)
&\le\frac{B_m}{2}+36\varepsilon_m\frac52\,4
                 +162\varepsilon_m^2\,2\notag\\
&\le\frac{B_m}{2}+468\varepsilon_m
\le\frac{B_m}{2}+500\varepsilon_m.\label{sym:eq:repair-energy}
\end{align}
For $x>1/2$, the atom in $\mu_0$ does not contribute to $L_{m,j}(x)$. Equation~\eqref{sym:h-bound} and $a_j\le1$ give $|L_{m,j}(x)-1|\le2\vartheta^x$. Hence
\begin{equation}\label{sym:eq:uniform-tail}
|F_{m,j}(x)-1|\le5\vartheta^x\qquad(x>1/2),
\end{equation}
uniformly in $m,j$.

\subsection{Exact finite symmetric WT witnesses}

Fix an integer $T\ge2$ and define
\begin{equation}\label{sym:eq:clipping}
\overline F_{m,j,T}(x)=\begin{cases}
F_{m,j}(x),&x<T-1,\\
\max\{F_{m,j}(x),1\},&T-1\le x<T,\\
1,&x\ge T.
\end{cases}
\end{equation}
This preserves mean coverage on the positive half-line. Indeed, for $0\le x<T-1/2$, the windows sample only arguments below $T$, where the profile has not decreased. For $x\ge T-1/2$, all sampled arguments are at least $T-1$, where the new profile is at least one. Therefore
\begin{equation}\label{sym:eq:clipped-coverage}
\sum_j\pi_j(g_{a_j}*\overline F_{m,j,T})(x)\ge1\quad(x\ge0).
\end{equation}
Because $F_{m,j}\ge0$, both the strip repair and the possible positive energy change on the tail are bounded by $2|F_{m,j}-1|$. From \eqref{sym:eq:uniform-tail},
\begin{align}
2\sum_j\pi_j\int(\overline F_{m,j,T}^2-H)
&\le\frac{B_m}{2}+500\varepsilon_m+
4\int_{T-1}^\infty5\vartheta^x\,dx\notag\\
&\le\frac{B_m}{2}+500\varepsilon_m+50\vartheta^{T-1}.
\label{sym:eq:alpha-bound}
\end{align}

Set
\begin{equation}\label{sym:eq:parameters}
v=2T,\qquad \sigma=4T,\qquad
\beta_m=B_m,\qquad
\alpha_{m,T}=\frac{B_m}{2}+500\varepsilon_m+50\vartheta^{T-1}.
\end{equation}
For each $j$ define
\begin{align}
W_{m,j,T}(x)&=g_{a_j}(x-T),\label{sym:eq:final-window}\\
t_{m,j,T}(y)&=\overline F_{m,j,T}(y+T)
            +\overline F_{m,j,T}(3T-y)-1.\label{sym:eq:final-table}
\end{align}
Give this pair probability $\pi_j$. This is a finite joint law with $m$ atoms.

\begin{proposition}\label{sym:prop:final}
The pairs \eqref{sym:eq:final-window}--\eqref{sym:eq:final-table} witness the strong WT triple $(v,\alpha_{m,T},\beta_m)$ in \eqref{sym:eq:parameters}. Every window and table is symmetric about $T$.
\end{proposition}
\begin{proof}
Every window has mass one and support in
$[T-a_j/2,T+a_j/2]\subseteq[0,2T]$, and its reflection about $T$ is itself. The mean squared norm of the random window is $B_m$.

Write $\overline F_j=\overline F_{m,j,T}$ and define the untranslated table
\[
U_j(x)=\overline F_j(x)+\overline F_j(\sigma-x)-1.
\]
Since $\overline F_j=1$ on $[T,\infty)$ and $\sigma=4T$, at least one of the two profiles equals one at every $x$. Thus $U_j\ge0$. It is supported in $[-1/2,\sigma+1/2]$, equals one on $(T,\sigma-T)$, and satisfies $U_j(\sigma-x)=U_j(x)$. The actual table is $t_{m,j,T}(y)=U_j(y+T)$. Consequently
\[
\supp t_{m,j,T}\subseteq[-T-1/2,3T+1/2]\subseteq[-2T,4T],
\]
it equals one on $(0,2T)=(0,\sigma-v)$, and it is symmetric about $T=(\sigma-v)/2$. All these functions are bounded for fixed $m,T$ and have compact support.

The opposite translations cancel in convolution. Since $g_{a_j}$ is even,
\[
\E(W*t)(x)=\sum_j\pi_j\bigl[(g_{a_j}*\overline F_j)(x)
+(g_{a_j}*\overline F_j)(\sigma-x)-1\bigr]\ge1
\]
for $0<x<\sigma$, by \eqref{sym:eq:clipped-coverage}. Every window is nonnegative, so the mean autocorrelation is nonnegative as well.

Finally the two edge regions do not overlap. Splitting at $\sigma/2$ and using reflection gives
\[
\norm{U_j}_2^2=\sigma+2\int_{\R}(\overline F_j^2-H).
\]
Translation preserves the norm, so \eqref{sym:eq:alpha-bound} gives $\E\norm{t}_2^2\le\sigma+\alpha_{m,T}$. This checks every original WT condition.
\end{proof}

As $m,T\to\infty$, $B_m\to4/3$, $\varepsilon_m\to0$, and $\vartheta^{T-1}\to0$. Hence
\[
\alpha_{m,T}\longrightarrow\frac23,\qquad
\beta_m\longrightarrow\frac43,\qquad
\alpha_{m,T}\beta_m\longrightarrow\frac89.
\]
This proves the atomwise symmetric upper bound in
Theorem~\ref{thm:sym-sharp}. Proposition~\ref{prop:wt-lower} gives the
matching lower bound. Proposition~\ref{prop:mean-symmetry} identifies
symmetry in expectation at the level of admissible triples, without
changing the strong property when present. These observations complete
the proof of Theorem~\ref{thm:sym-sharp}. For an explicit single-parameter sequence one may take
\[
T(m)=2+\left\lceil\frac{\log m}{\log(3/2)}\right\rceil.
\]
Then $v=O(\log m)$ and $2\sqrt{\alpha_{m,T(m)}\beta_m}=4\sqrt2/3+O(1/m)$; constants here are absolute and unoptimized.

\begin{proof}[Proof of Corollary~\ref{cor:optimization}]
Theorems~\ref{thm:wt-sharp} and~\ref{thm:sym-sharp} determine the
infimum of $2\sqrt{\alpha\beta}$ in each stated class. For every
WT triple,
\[
 \alpha+\beta\geq2\sqrt{\alpha\beta}\geq\qt.
\]
Conversely, apply the dilation in Lemma~\ref{lem:WT-operations} with
$\tau=\sqrt{\alpha/\beta}$. The two new energy parameters are both
$\sqrt{\alpha\beta}$, so their sum is $2\sqrt{\alpha\beta}$.
This dilation preserves finiteness, strongness, and determinism when
present. It also preserves atomwise symmetry, with the centers and
prescribed intervals dilated by $1/\tau$, and preserves symmetry in
expectation. Applying it to the corresponding near-optimal sequences
proves the assertions for $\alpha+\beta$.

The quantities $x_1,x_2,x_3$ in~\cite[Conjecture~7.1]{COT} are the
infima over all WT triples, triples with deterministic witnesses, and
triples with symmetric witnesses, respectively. The results just proved
give~\eqref{eq:three-infima} for either of the two interpretations of
symmetry specified in that paper. The constructions in the two restricted
classes are separate; this argument asserts nothing about their
intersection.
\end{proof}

\section{Ruler energy and the critical diameter regime}\label{sec:diameter}

We now turn from the optimization of WT triples to their
application to finite Golomb rulers. The connection is
provided by an energy inequality: replacing each mark
by a short interval allows the restriction on repeated
differences to be expressed as an upper bound on a
convolution norm. Combined with a suitable window and
table, this gives a lower bound on the diameter.
Using the explicit triangular construction, we also
obtain a positive linear correction term, which
excludes the critical diameter regime.

\begin{lemma}[Ruler energy]\label{lem:ruler-energy}
Let $\cA=\{0=a_1<\cdots<a_n=D\}$ be a $\gamma$-Golomb ruler with
$n>\gamma$. For $h>0$, put
\begin{equation}\label{eq:ruler-fattening}
 s=\frac{D+1}{h},\qquad
 f(x)=h\sum_{i=1}^n\one_{[a_i/h,(a_i+1)/h)}(x).
\end{equation}
Then $f\geq0$ is supported in $[0,s]$ and has mass $n$.
If a finite random window has atomwise mass one, nonnegative mean
autocorrelation, and $\E\norm{w}_2^2\leq\beta$, then
\begin{equation}\label{eq:ruler-energy}
 \E\norm{f*\widetilde w}_2^2
 \leq U:=\gamma h+(n-\gamma)\beta.
\end{equation}
If a jointly distributed table satisfies
$\E(w*t)\geq1$ on $(0,s)$ and $\E\norm{t}_2^2\leq s+a$, then
\begin{equation}\label{eq:ruler-cauchy}
 n^2\leq(s+a)U.
\end{equation}
Neither a support bound for $w$ nor a plateau condition for $t$ is
needed in these inequalities.
\end{lemma}
\begin{proof}
Let $m(d)=|\{(a,a')\in\cA^2:a-a'=d\}|$ and
$\Lambda(x)=(1-|x|)_+$. Since $m(0)=n$, $m(d)\leq\gamma$ for
$d\ne0$, and $\sum_{d\in\Z}\Lambda(x-d)=1$,
\[
 (f*\widetilde f)(x)
 =h\sum_{d\in\Z}m(d)\Lambda(hx-d)
 \leq\gamma h+(n-\gamma)h\Lambda(hx).
\]
Pair with $K=\E(w*\widetilde w)$. It has mass one and satisfies
$0\leq K(x)\leq K(0)\leq\beta$. As
$\int_\R h\Lambda(hx)\,dx=1$, the autocorrelation identity gives
\eqref{eq:ruler-energy}. The sign $n-\gamma>0$ is used here.
Adjointness, nonnegativity of $f$, and mean coverage give
\[
 \E\ip{f*\widetilde w}{t}
 =\int_\R f(x)\E(w*t)(x)\,dx\geq n.
\]
Cauchy--Schwarz on the joint probability space and the line proves
\eqref{eq:ruler-cauchy}.
\end{proof}

For the remainder of this section set
\[
 N=\sqrt n,\qquad h=N^3,\qquad s=\frac{D+1}{N^3},
 \qquad S=\gamma s.
\]
First apply Lemma~\ref{lem:ruler-energy} with the deterministic window
$w=\gamma\one_{[0,1/\gamma]}$ and table
$t=\one_{[-1/\gamma,s]}$. Their coverage is one on $[0,s]$,
their energies are $\gamma$ and $s+1/\gamma$, and hence
\[
 N^4\leq(S+1)(N^3+N^2-\gamma)
       \leq(S+1)N^2(N+1).
\]
Thus, without any diameter upper bound,
\begin{equation}\label{eq:baseline}
 S\geq N-2+\frac1{N+1}.
\end{equation}

\begin{proof}[Proof of Theorem~\ref{thm:critical}]
Dilate the triangular window and the auxiliary tables of
Lemma~\ref{lem:aux-tables} by $d=\gamma/\sqrt2$.
More explicitly, use $w_d(x)=d w_0(dx)$ and the table
$t_{ds}(dx)$, where $t_{ds}$ denotes the auxiliary table at base length
$ds$. These functions cover $[0,s]$. The window energy is
$\beta=(4/3)d=\gamma\ct$, and the table energy is at most $s+a(s)$,
where the following nonnegative error parameter is admissible:
\begin{equation}\label{eq:diam-table-error}
 a(s)=\frac{\ct}{\gamma}+\varepsilon_\gamma(s),\qquad
 \varepsilon_\gamma(s)
 =\frac{8\sqrt2}{\gamma}
       \left(\frac23\right)^{\lfloor S/\sqrt2\rfloor}.
\end{equation}
For the stated range $n\geq\max\{16,\gamma+1\}$, formula
\eqref{eq:baseline} gives $S/\sqrt2>1$, so in particular the tail estimate
in that lemma applies.

The ruler energy is bounded by
\[
 U=\gamma N^3+(N^2-\gamma)\gamma\ct
   =\gamma(N^3+\ct N^2-\ct\gamma)>0.
\]
By~\eqref{eq:ruler-cauchy},
\begin{align}
 D+1
 &\geq\frac{N^7}{\gamma(N^3+\ct N^2-\ct\gamma)}
      -\frac{\ct N^3}{\gamma}-N^3\varepsilon_\gamma(s)
      \notag\\
 &\geq\frac{N^4-2\ct N^3+\ct^2N^3/(N+\ct)}{\gamma}
      -N^3\varepsilon_\gamma(s).
      \label{eq:diam-division}
\end{align}
The second inequality drops the favorable term $-\ct\gamma$ in the
denominator and uses polynomial division. Since
\[
 \frac{\ct^2N^3}{N+\ct}\geq\ct^2N^2-\ct^3N,
\]
it remains to bound the error. For $N\geq4$, \eqref{eq:baseline} and
$1/\sqrt2>2/3$ give
\[
 \left\lfloor\frac S{\sqrt2}\right\rfloor
 \geq\frac S{\sqrt2}-1
 \geq\frac{2N-7}{3}.
\]
Consequently,
\begin{equation}\label{eq:diam-error-explicit}
 \gamma\varepsilon_\gamma(s)
 \leq12\left(\frac23\right)^{(2N-7)/3}.
\end{equation}
Combining these inequalities proves~\eqref{eq:diam-explicit}.
Its last term decays exponentially in $N$ up to a polynomial factor,
which also proves~\eqref{eq:diam-asymptotic}.

For the explicit critical threshold, assume $N\geq40$ and put
$\delta_N=\gamma\varepsilon_\gamma(s)$. The function
$N(2/3)^{(2N-7)/3}$ decreases on $[40,\infty)$, so
\[
 N\delta_N
 \leq480\left(\frac23\right)^{24}
 <\frac29=\frac{\ct^2}{4}.
\]
Also $\ct^3N\leq\ct^2N^2/4$. Subtracting the critical diameter from
\eqref{eq:diam-division} therefore yields
\[
 D-\frac{N^4-2\ct N^3}{\gamma}
 \geq\frac{\ct^2N^2-\ct^3N-N^3\delta_N}{\gamma}-1
 \geq\frac{\ct^2n}{2\gamma}-1.
\]
If $n\geq5\gamma$, the last expression is at least $11/9$.
This proves~\eqref{eq:critical-margin}. For any $b\geq\qt$, the
upper bound~\eqref{eq:diam-assumption} is at most the excluded critical
diameter, proving the emptiness assertion used in
Corollary~\ref{cor:conjecture}.
\end{proof}

\begin{corollary}[Real 1-separated rulers]
\label{cor:real-rulers}
Let $G_{\R}(n)$ denote the minimum length of a
real $1$-separated ruler in the sense of
Notik~\cite{Notik}. For $n\ge16$,
\begin{align*}
G_{\R}(n)\ge{}&
n^2-\qt n^{3/2}+\frac89n-\ct^3\sqrt n-1\\
&-12n^{3/2}
\left(\frac23\right)^{(2\sqrt n-7)/3}.
\end{align*}
Consequently,
\[
G_{\R}(n)\ge
n^2-\frac{4\sqrt2}{3}n^{3/2}
+\frac89n-O(\sqrt n).
\]
This improves the asymptotic lower bound
$n^2-2n^{3/2}+n$ in~\cite[Theorem~3]{Notik}.
\end{corollary}

\begin{proof}
Let $0=x_1<\cdots<x_n=L$ be a real
$1$-separated ruler. Its positive differences
are distinct and pairwise separated by at
least one, as are its negative differences.
Together with zero, they form a
$1$-separated subset $S$ of $\R$.

For $\Lambda(t)=(1-|t|)_+$, any
$1$-separated set satisfies
\[
\sum_{d\in S}\Lambda(t-d)\le1.
\]

For $h>0$, define
\[
f(t)=h\sum_{i=1}^n
\one_{[x_i/h,(x_i+1)/h)}(t).
\]
This function is nonnegative, supported in
$[0,(L+1)/h]$, and has mass $n$. Moreover,
\[
(f*\widetilde f)(t)
=h\left[n\Lambda(ht)
+\sum_{d\in S\setminus\{0\}}\Lambda(ht-d)\right]
\le h\bigl[1+(n-1)\Lambda(ht)\bigr].
\]

Thus the energy estimate~\eqref{eq:ruler-energy}
of Lemma~\ref{lem:ruler-energy} remains valid
with $\gamma=1$, even though the marks need
not be integers. The subsequent
argument proving Theorem~\ref{thm:critical}
uses only this energy bound and the
window-and-table estimates. Applying
that argument with $\gamma=1$ yields
the stated inequalities.
\end{proof}

\section{A support-independent primitive estimate}\label{sec:cdf}

The primitive estimate below only uses the energy and coverage of a
window-and-table pair.  In particular, the length of the covered interval
need not exceed the support diameter of the window.
All random laws in this section are finite joint laws; independence is
never assumed.

\begin{lemma}[Primitive estimate]\label{lem:cdf}
Let \(s>0\), and let \(w,t\) be a pair of random functions.  Suppose that
every window is a nonnegative integrable function of mass one, that
\[
 \mu=\E\int_{\R}|x|w(x)\,dx<\infty,
\]
and that the tables satisfy
\[
 \E(w*t)(x)\geq1\quad\text{for almost every }x\in(0,s),
 \qquad
 \E\lVert t\rVert_2^2\leq s+a,
 \qquad a\geq0.
\]
The tables may have both signs.  Let \(f\geq0\) be a deterministic
integrable function supported in \([0,s]\), with mass \(n>0\), and suppose
that, for \(Z=f*\widetilde w\),
\[
 \E\lVert Z\rVert_2^2\leq U<\infty.
\]
Set
\[
 \chi=\frac{n}{s+a},
 \qquad
 \cE=U-\frac{n^2}{s+a},
 \qquad
 F(z)=\int_0^z f(x)\,dx.
\]
Then \(\cE\geq0\), and, for every \(z\in[0,s]\), with \(p=z/s\),
\begin{equation}\label{cdf:primitive-bound}
 |F(z)-np|
 \leq
 \sqrt{\cE s\,p(1-p)}
 +28\chi(a+\mu)+9\sqrt{\mu\cE}.
\end{equation}
The constants do not depend on any window support or plateau length.
\end{lemma}

\begin{proof}
Put
\[
 Q=\one_{[0,s]}*\widetilde w,
 \qquad
 M_s=\E\iint_{\R^2}\min\{s,|x-y|\}w(x)w(y)\,dx\,dy.
\]
The overlap formula for two translates of an interval gives
\(\E\lVert Q\rVert_2^2=s-M_s\).  Also \(0\leq Q\leq1\), and
adjointness and coverage give \(\E\langle Q,t\rangle\geq s\).
Consequently, with \(d=a-M_s\),
\begin{equation}\label{cdf:table-residual}
 \E\lVert t-Q\rVert_2^2\leq d.
\end{equation}
In particular, \(0\leq d\leq a\).
Similarly,
\(\E\langle Z,t\rangle=\int f\,\E(w*t)\geq n\), so
\begin{equation}\label{cdf:ruler-residual}
 \E\lVert Z-\chi t\rVert_2^2
 \leq U-2\chi n+\chi^2(s+a)=\cE.
\end{equation}
This also proves \(\cE\geq0\).  These adjoint pairings are absolutely
integrable even when \(t\) has both signs: positivity of \(f,w\) and
Cauchy--Schwarz bound the corresponding absolute integrals by the
finite \(L^2\) quantities above.

Fix \(z\in[0,s]\), and write
\[
 \varphi=\one_{[0,z]}-p\one_{[0,s]},
 \qquad r=Z-\chi t.
\]
The function \(\varphi\) has integral zero, total variation at most two,
oscillation at most one, supremum norm at most one, and
\(\lVert\varphi\rVert_2^2=sp(1-p)\).  Thus
\begin{equation}\label{cdf:contrast-residual}
 \bigl|\E\langle r,\varphi\rangle\bigr|
 \leq\sqrt{\cE s\,p(1-p)}.
\end{equation}

We next control the table contribution.  On \((0,s)\), put
\(g=\E(w*t)-1\geq0\).  The inequality
\(2\langle Q,t\rangle\leq\lVert Q\rVert_2^2+\lVert t\rVert_2^2\)
implies
\[
 0\leq\int_0^s g
 =\E\langle Q,t\rangle-s
 \leq\frac d2.
\]
Hence \(\bigl|\E\langle w*t,\varphi\rangle\bigr|\leq d/2\).
For each joint atom, let
\(\psi=\varphi-\widetilde w*\varphi\).
The translation estimate for functions of bounded variation gives
\[
 \E\lVert\psi\rVert_1\leq2\mu.
\]
Since \(\widetilde w*\varphi\) is an average of values of \(\varphi\),
its oscillation bound also gives
\(\lVert\psi\rVert_\infty\leq1\), and therefore
\(\E\lVert\psi\rVert_2^2\leq2\mu\).
Adjointness, \(0\leq Q\leq1\), and
\eqref{cdf:table-residual} now yield
\begin{equation}\label{cdf:table-contrast}
 \bigl|\E\langle t,\varphi\rangle\bigr|
 \leq \frac d2+2\mu+\sqrt{2d\mu}.
\end{equation}

It remains to remove the smoothing by \(w\).
Fix a window atom and put
\[
 \mu_w=\int_{\R}|x|w(x)\,dx,
 \qquad R_w=2\mu_w.
\]
A density of mass one has \(\mu_w>0\).
Markov's inequality gives
\(\int_{-R_w}^{R_w}w\geq1/2\), whence, for every interval \(J\),
\begin{equation}\label{cdf:interval-unsmoothing}
 \int_J f
 \leq2\int_{J+[-R_w,R_w]}Z.
\end{equation}
Indeed, each point of \(J\) contributes at least half of its \(f\)-mass
to the enlarged interval under convolution with \(\widetilde w\).

The jumps of \(\varphi\) at \(0,z,s\) have coefficients
\[
 c_0=1-p,\qquad c_z=-1,\qquad c_s=p,
\]
whose absolute values sum to two.  Coincident jumps may be combined
when \(z=0\) or \(z=s\).
Let \(J_{b,u}\) be the interval between \(b\) and \(b+u\).
Then
\[
 |\varphi(y)-\varphi(y-u)|
 \leq\sum_{b\in\{0,z,s\}}|c_b|\one_{J_{b,u}}(y).
\]
Define the nonnegative, atom-dependent test function
\[
 W(x)=
 2\int_{\R}w(u)
 \sum_{b\in\{0,z,s\}}|c_b|
 \one_{J_{b,u}+[-R_w,R_w]}(x)\,du.
\]
Direct integration gives
\begin{equation}\label{cdf:unsmoothing-test}
 \lVert W\rVert_\infty\leq4,\qquad
 \lVert W\rVert_1\leq4(\mu_w+2R_w)=20\mu_w,\qquad
 \lVert W\rVert_2^2\leq80\mu_w.
\end{equation}
Using \(\langle Z,\varphi\rangle=\langle f,w*\varphi\rangle\),
the jump estimate and \eqref{cdf:interval-unsmoothing} imply
\[
 |\langle f,\varphi\rangle-\langle Z,\varphi\rangle|
 \leq\langle Z,W\rangle.
\]
Take expectations and write
\(Z=\chi Q+\chi(t-Q)+r\).
By \eqref{cdf:table-residual}, \eqref{cdf:ruler-residual},
\eqref{cdf:unsmoothing-test}, and Cauchy--Schwarz on the joint law,
\begin{equation}\label{cdf:unsmoothing-bound}
 \bigl|\langle f,\varphi\rangle-\E\langle Z,\varphi\rangle\bigr|
 \leq20\chi\mu+\chi\sqrt{80d\mu}+\sqrt{80\mu\cE}.
\end{equation}
Combining \eqref{cdf:contrast-residual},
\eqref{cdf:table-contrast}, and \eqref{cdf:unsmoothing-bound} gives
\[
 |F(z)-np|
 \leq\sqrt{\cE s\,p(1-p)}
 +\chi\left[
 \frac d2+22\mu+(\sqrt{80}+\sqrt2)\sqrt{d\mu}
 \right]
 +\sqrt{80\mu\cE}.
\]
Finally, use \(d\leq a\),
\(\sqrt{d\mu}\leq(d+\mu)/2\),
\(\sqrt{80}+\sqrt2<11\), and \(\sqrt{80}<9\).
The bracket is at most \(6d+(55/2)\mu\leq28(a+\mu)\),
which proves \eqref{cdf:primitive-bound}.
\end{proof}

\begin{lemma}[Quadratic inversion]\label{lem:inversion}
Suppose that \(p,u\in[0,1]\), \(\varepsilon,\eta\geq0\), and
\[
 |p-u|\leq\sqrt{\varepsilon p(1-p)}+\eta.
\]
Then
\begin{equation}\label{cdf:quadratic-inversion}
 |p-u|
 \leq
 \eta+\frac{\varepsilon}{2}
 +\sqrt{\varepsilon u(1-u)+\varepsilon\eta
               +\frac{\varepsilon^2}{4}}.
\end{equation}
\end{lemma}

\begin{proof}
Put \(x=|p-u|\).  If \(x\leq\eta\), there is nothing to prove.
Otherwise, the \(1\)-Lipschitz property of \(y\mapsto y(1-y)\) on
\([0,1]\) gives \(p(1-p)\leq u(1-u)+x\).  Squaring
\(x-\eta\leq\sqrt{\varepsilon[u(1-u)+x]}\) and taking the upper
root of the resulting quadratic proves
\eqref{cdf:quadratic-inversion}.
\end{proof}

We record the translation convention used below.
For a shift \(b\), which may depend on the joint atom, set
\begin{equation}\label{cdf:joint-translation}
 w_c(x)=w(x+b),\qquad t_c(x)=t(x-b).
\end{equation}
The opposite signs ensure \(w_c*t_c=w*t\).
Both \(L^2\) norms and the autocorrelation \(w*\widetilde w\) are
unchanged.  Thus coverage and the energy of \(f*\widetilde w\)
are preserved.  Lemma~\ref{lem:cdf} imposes no support condition
that could be affected by this translation.

\section{Uniform distribution of the marks}\label{sec:marks}

We next study the distribution of the individual marks
of a dense Golomb ruler. The main difficulty is to
pass from the convolution energy estimates to estimates
for the cumulative number of marks in an interval.
The support-independent primitive estimate of
Lemma~\ref{lem:cdf} provides this passage.

The proof uses the explicit deterministic witnesses of
Proposition~\ref{prop:finite-strong}. By translating
each window and its associated table in opposite
directions, we keep the first absolute moment of the
window bounded independently of the truncation
parameter. This makes it possible to obtain constants
uniform over all strong WT triples being compared.
We also use Lemma~\ref{lem:ruler-energy}, the baseline
estimate~\eqref{eq:baseline}, and
Lemma~\ref{lem:inversion}.

Fix a positive integer \(\gamma\) and first suppose that \(b<\qt\).
Write
\[
 \Delta=\qt-b>0.
\]
Let
\[
 \cA=\{0=a_1<a_2<\cdots<a_n=D\}\subset\Z
\]
be a \(\gamma\)-Golomb ruler satisfying
\begin{equation}\label{marks:diameter-hypothesis}
 D\leq\frac{n^2-bn^{3/2}}{\gamma}.
\end{equation}
Throughout the proof \(n\) is above a common threshold depending
only on \(\gamma,b\).  In particular, \(n>\gamma\).
Put
\[
 N=\sqrt n,\qquad h=N^3,\qquad
 s=\frac{D+1}{h},\qquad S=\gamma s.
\]
The baseline estimate \eqref{eq:baseline} and
\eqref{marks:diameter-hypothesis} give
\begin{equation}\label{marks:length-bounds}
 N-2+\frac1{N+1}
 \leq S
 \leq N-b+\gamma N^{-3}.
\end{equation}
Consequently \(S=N+O_{\gamma,b}(1)\), and \(N/2\leq S\leq2N\)
for all sufficiently large \(n\).

\paragraph{A finite witness at the required length.}
Let \(\rho=1-e^{-1}\), and choose
\begin{equation}\label{marks:truncation-choice}
 T=T(n)=1+
 \left\lceil\frac{4\log N}{-\log\rho}\right\rceil.
\end{equation}
By Proposition~\ref{prop:finite-strong}, the deterministic window
\[
 w_T(x)=w_0(x-T),\qquad
 w_0(x)=2(1-x)\one_{[0,1]}(x),
\]
has a strong WT witness with support parameter \(T+1\),
window energy \(4/3\), and table excess at most
\[
 \frac23+C_0\rho^{T-1},
\]
where \(C_0\) is absolute.  Dilate this witness by
\[
 d=\frac{\gamma}{\sqrt2}.
\]
The resulting parameters may be taken to be
\begin{equation}\label{marks:finite-parameters}
 v_n=\frac{T+1}{d},\qquad
 \beta_n=\frac43d=\gamma\ct,\qquad
 \mathfrak{a}_n=\frac{\ct}{\gamma}+\delta_n,
 \qquad
 \delta_n=\frac{C_0\rho^{T-1}}{d}
 \leq\frac{C_1}{\gamma N^4},
\end{equation}
with an absolute \(C_1\).
The original strong-WT length condition is satisfied at the
prescribed length \(s\).  Indeed, by \eqref{marks:length-bounds},
it is enough that
\[
 N-2\geq2\sqrt2\,(T+1),
\]
which holds above an absolute threshold because \(T=O(\log N)\).
Thus the finite family supplies a table at length \(s\) with
energy at most \(s+\mathfrak{a}_n\).

The growing translation \(T\) does not enter the first moment in
Lemma~\ref{lem:cdf}.
Before applying that lemma, translate the dilated window by \(T/d\)
and the table in the opposite direction, as in
\eqref{cdf:joint-translation}.
The window becomes the fixed function
\[
 \widehat w_n(x)=d\,w_0(dx).
\]
In particular,
\begin{equation}\label{marks:first-moment}
 \mu=\int_{\R}|x|\widehat w_n(x)\,dx
     =\frac1{3d}=\frac{\sqrt2}{3\gamma}.
\end{equation}
Coverage, table energy, and window energy are unchanged.
The translated table need no longer be in the original support format;
this is immaterial for Lemma~\ref{lem:cdf}.

\paragraph{Interval thickening and exact energy division.}

Define
\[
 f(x)=h\sum_{j=1}^n
 \one_{[a_j/h,(a_j+1)/h)}(x).
\]
It is nonnegative, supported in \([0,s]\), and has mass \(n\).
Lemma~\ref{lem:ruler-energy} gives
\begin{equation}\label{marks:ruler-energy}
 \E\lVert f*\widetilde{\widehat w_n}\rVert_2^2
 \leq U
 :=\gamma N^3+(N^2-\gamma)\beta_n
 =\gamma N^3+\gamma\ct N^2-\gamma^2\ct.
\end{equation}
The expectation notation is harmless here; the chosen witness is
deterministic.
Set
\[
 \cE=U-\frac{N^4}{s+\mathfrak{a}_n}\geq0,\qquad
 \chi=\frac{n}{s+\mathfrak{a}_n}.
\]
Let
\[
 x_n=\ct-b+\gamma\delta_n+\gamma N^{-3}.
\]
Then \eqref{marks:length-bounds} implies
\(s+\mathfrak{a}_n\leq(N+x_n)/\gamma\), with a positive denominator.
The exact identity
\[
 \frac{N^4}{N+x_n}
 =N^3-x_nN^2+\frac{x_n^2N^2}{N+x_n}
\]
therefore yields
\begin{align}
 \cE
 &\leq
 \gamma N^3+\gamma\ct N^2-\gamma^2\ct
       -\frac{\gamma N^4}{N+x_n}\notag\\
 &=\gamma N^2(\ct+x_n)-\gamma^2\ct
       -\frac{\gamma x_n^2N^2}{N+x_n}\notag\\
 &\leq
 \gamma n\bigl(\Delta+\gamma\delta_n+\gamma N^{-3}\bigr).
 \label{marks:energy-excess}
\end{align}
In the last step we discarded only nonpositive terms.

\paragraph{Primitive and quantile estimates.}
At
\[
 z_\ell=\frac{a_\ell+1}{h},
 \qquad
 u=\frac{\ell}{n},
 \qquad
 p_\ell=\frac{a_\ell+1}{D+1},
\]
the primitive satisfies \(F(z_\ell)=\ell\) exactly.
Set
\[
 \varepsilon=\frac{\cE s}{n^2},\qquad
 \eta=\frac{28\chi(\mathfrak{a}_n+\mu)+9\sqrt{\mu\cE}}{n}.
\]
Lemma~\ref{lem:cdf} gives
\[
 |p_\ell-u|
 \leq\sqrt{\varepsilon p_\ell(1-p_\ell)}+\eta.
\]
All estimates that follow are uniform in \(\ell\), in the ruler,
and in the strong WT triple against which the final coefficient
is compared.  Equations
\eqref{marks:length-bounds}--\eqref{marks:energy-excess} imply
\begin{equation}\label{marks:cdf-parameters}
 \cE=O_{\gamma,b}(n),\qquad
 \chi=O_\gamma(N),\qquad
 \eta=O_{\gamma,b}(N^{-1}),\qquad
 \varepsilon
 \leq\frac{\Delta}{N}+O_{\gamma,b}(N^{-2}).
\end{equation}
For the last inequality, use
\[
 \varepsilon
 \leq
 \frac{S}{N^2}
 \bigl(\Delta+\gamma\delta_n+\gamma N^{-3}\bigr),
 \qquad S=N+O_{\gamma,b}(1),
 \qquad \gamma\delta_n=O(N^{-4}).
\]

By Lemma~\ref{lem:inversion} and
\eqref{marks:cdf-parameters},
\begin{equation}\label{marks:quantile-estimate}
 |p_\ell-u|
 \leq\sqrt{\varepsilon u(1-u)}+O_{\gamma,b}(N^{-1}).
\end{equation}
Indeed, the terms
\(\eta+\varepsilon/2+
\sqrt{\varepsilon\eta+\varepsilon^2/4}\)
are all \(O_{\gamma,b}(N^{-1})\).
The exact conversion back to the mark is
\[
 a_\ell-uD=(D+1)(p_\ell-u)+u-1,
\]
and hence
\begin{equation}\label{marks:mark-conversion}
 |a_\ell-uD|\leq(D+1)|p_\ell-u|+1.
\end{equation}
Since
\[
 D+1=\frac{N^4}{\gamma}+O_{\gamma,b}(N^3),
\]
the nonprincipal term in \eqref{marks:quantile-estimate}
contributes \(O_{\gamma,b}(N^3)=O_{\gamma,b}(n^{3/2})\).
For the principal term, \(\Delta>0\) is fixed, so
\[
 \sqrt{\Delta+O_{\gamma,b}(N^{-1})}
 \leq\sqrt{\Delta}+O_{\gamma,b}(N^{-1}).
\]
This changes the leading mark bound by only
\(O_{\gamma,b}(N^{5/2})=O_{\gamma,b}(n^{5/4})\), uniformly
in \(u\in[0,1]\).
We conclude that
\begin{equation}\label{marks:pointwise}
 \left|a_\ell-\frac{\ell}{n}D\right|
 \leq
 \frac{n^{7/4}}{\gamma}
 \sqrt{\frac{\ell}{n}\left(1-\frac{\ell}{n}\right)(\qt-b)}
 +O_{\gamma,b}(n^{3/2}).
\end{equation}
The constant is allowed to worsen as \(b\) approaches \(\qt\);
no passage to the critical case is being made through that constant.

\paragraph{Endpoint indices.}
If \(0<\delta\leq1/2\) and
\(\min\{\ell,n-\ell\}\leq\delta(n+1)\), then
\[
 u(1-u)\leq\delta(1-\delta)+\frac{\delta}{n}.
\]
For example, put \(v=\min\{u,1-u\}\) and use
\(v\leq\delta(1+1/n)\), together with the monotonicity and
\(1\)-Lipschitz property of \(v(1-v)\) on \([0,1/2]\).
The extra term under the square root in \eqref{marks:pointwise}
contributes at most
\[
 \frac{\sqrt{(\qt-b)\delta}}{\gamma}\,n^{5/4}.
\]
It is absorbed in \(O_{\gamma,b}(n^{3/2})\), uniformly for
\(0<\delta\leq1/2\).  Thus
\begin{equation}\label{marks:endpoints}
 \left|a_\ell-\frac{\ell}{n}D\right|
 \leq
 \frac{\sqrt{\delta(1-\delta)(\qt-b)}}{\gamma}\,n^{7/4}
 +O_{\gamma,b}(n^{3/2}).
\end{equation}

The same constant and threshold can therefore be chosen for all
$0<\delta\leq1/2$. This completes the proof of Theorem~\ref{thm:marks}.

\section{A shared difference budget and the largest gap}\label{sec:gaps}

Bado~\cite[Corollary~1.3]{Bado} obtained the
largest-gap bound of Theorem~\ref{thm:gap},
together with more general inequalities for
sums of the largest gaps. We give an alternative
proof that does not require a WT witness.
Its essential feature is that the two blocks
use a single bound on the number of
representations of each difference.

\begin{proof}[Proof of Theorem~\ref{thm:gap}]
Split the ruler at a largest gap $g$ into two nonempty consecutive blocks
$\cA_1,\cA_2$. Let $n_j=|\cA_j|$ and $d_j=\diam(\cA_j)$, so
$n_1+n_2=n$ and $d_1+d_2=D-g$. For an integer $m\geq1$ define, on
$x\in\Z$,
\[
 f_j(x)=|\cA_j\cap[x-m+1,x]|.
\]
Then $\sum_xf_j(x)=n_jm$, and the support of $f_j$ contains at most
$d_j+m$ integers. If $r_j(d)$ counts positive differences of size $d$
inside $\cA_j$, the global multiplicity condition gives
$r_1(d)+r_2(d)\leq\gamma$. Hence
\begin{align*}
 \sum_{j=1}^2\sum_x f_j(x)^2
 &=nm+2\sum_{d=1}^{m-1}(m-d)(r_1(d)+r_2(d))\\
 &\leq nm+\gamma m(m-1).
\end{align*}
Two applications of Cauchy--Schwarz give
\[
 \frac{n^2m^2}{D-g+2m}
 \leq\sum_{j=1}^2\frac{n_j^2m^2}{d_j+m}
 \leq nm+\gamma m(m-1).
\]
Rearranging and using $n>\gamma$,
\begin{align*}
 g
 &\leq D+2m-\frac{n^2m}{n+\gamma(m-1)}\\
 &=D-\frac{n^2}{\gamma}+2m
   +\frac{n^2(n-\gamma)}{\gamma(\gamma m+n-\gamma)}\\
 &\leq D-\frac{n^2}{\gamma}+2m+\frac{n^3}{\gamma^2m}.
\end{align*}
Choose $m=\lceil n^{3/2}/(\gamma\sqrt2)\rceil$.
The last two terms are at most $2\sqrt2\,n^{3/2}/\gamma+2$,
which proves~\eqref{eq:gap-unconditional}. Substitution of the diameter
upper bound proves~\eqref{eq:gap-main}.
\end{proof}

\begin{proof}[Proof of Corollary~\ref{cor:conjecture}]
If $b<\qt$, apply Theorem~\ref{thm:marks}. By
Theorem~\ref{thm:wt-sharp}, every compared strong WT triple satisfies
$2\sqrt{\alpha\beta}\geq\qt$, so replacing $\qt$ by
$2\sqrt{\alpha\beta}$ in~\eqref{eq:marks-endpoint} preserves the same
constant and threshold. Theorem~\ref{thm:gap} and
Lemma~\ref{lem:gap-barrier} give
\[
 \frac{2\sqrt2-b}{\gamma}n^{3/2}+2
 \leq\frac{2\sqrt{\beta(\alpha+v)}-b}{\gamma}n^{3/2}+2.
\]
Choose the common threshold large enough that $n>\gamma$.
For $b\geq\qt$, Theorem~\ref{thm:critical} shows that the diameter
hypothesis is empty for $n\geq\max\{1600,5\gamma\}$.
All constants and thresholds depend only on $\gamma,b$. The endpoint
argument in Theorem~\ref{thm:marks} is uniform in $\delta$.
Increasing the positive remainder constant changes the non-strict mark
bound to the strict form used in~\cite[Conjecture~4.1]{COT} if desired.
\end{proof}

\begin{remark}[Centering and scope]
Replacing $(\ell/n)D$ with $((\ell-1)/(n-1))D$ changes the center by at
most $D/n$, which is $O_{\gamma,b}(n)$ under the diameter assumption.
The same distribution conclusion therefore holds for that convention.
The assumption $D\leq(n^2-bn^{3/2})/\gamma$, with $b$ fixed, is stronger
than the sole asymptotic relation $D\sim n^2/\gamma$.
The sharp constant $\qt$ is the infimum of the WT optimization problem;
the argument does not identify the optimal asymptotic diameter coefficient
of Sidon sets. In particular, no family of Sidon sets attaining the
WT coefficient is constructed.
\end{remark}

\section{Conclusion}\label{sec:conclusion}

The results of this paper determine the exact optimal
constant in the window-and-table framework of Carter,
O'Bryant, and Tao. The universal lower bound
$\alpha\beta\geq 8/9$ holds for all WT triples,
including signed witnesses, and is approached by
finite strong witnesses both in the deterministic
class and, separately, in the atomwise symmetric
class. Consequently, the infima of $\alpha+\beta$
and $2\sqrt{\alpha\beta}$ are both $4\sqrt2/3$,
and neither of the strict inequalities proposed
in~\cite[Conjecture~7.1]{COT} holds.

The renewal construction and a support-independent
primitive estimate establish the positional
assertion of~\cite[Conjecture~4.1]{COT} with a
remainder uniform over the strong WT triples,
strengthening the fixed-triple result of
Bado~\cite{Bado}. A separate combinatorial
counting argument gives an alternative proof
of the largest-gap bound already obtained
there, with an additive error of two.
The constants and thresholds in the positional
estimate are independent of the strong WT
triple being compared and of the endpoint
parameter $\delta$.

These results establish the sharpness of the WT
optimization problem, but do not determine the
optimal second-order diameter coefficient for
Sidon sets or Golomb rulers. Neither the attainment
of the WT infimum by a finite witness nor its value
under the simultaneous requirements of determinism
and atomwise symmetry is established here.

\section*{Acknowledgments}

The main mathematical results were discovered by ChatGPT (GPT-6 Pro, OpenAI). Two separate mathematical audits were conducted by GPT-6 Astra and GPT-6 Pro (OpenAI). The author takes full responsibility for the mathematical statements, proofs, references, and final content of the manuscript.

\makeatletter
\@ifundefined{enddoc@text}{}{\enddoc@text\let\enddoc@text\@empty}
\makeatother
\clearpage
\section*{Addendum}\label{note:v3}
In reviewing the literature after version~2, I realized that I had
overlooked several relevant contributions.

Akwei's manuscripts~\mbox{\cite{AkweiRamp,AkweiSym}} and
Chen's paper~\cite{Chen} were already available online when I posted
a draft of this paper on 15~November 2026
\mbox{(\href{https://github.com/patrizio-cintioli/patrizio-cintioli.github.io/blob/c96794c0ae662bce6f07949c4d65b2ac547d9d0b/papers/On_the_Distribution_of_Dense_Golomb_Rulers.pdf}{GitHub commit \texttt{c96794c}})}.
The first arXiv version (1~December 2026) was essentially the same
manuscript, with the addition of Corollary~\ref{cor:real-rulers}.
The second version (2~December 2026) revised only the acknowledgments.

By the time of the arXiv submission, Akwei's revised manuscript~\cite{AkweiNov},
the joint preprint by Akwei and Williams~\cite{AW}, and Fang's
paper~\cite{FangApprox} were also available online.
I apologize to the authors for these inadvertent omissions.
I make no claim of priority for the overlapping results.

\textit{Ramp and symmetry.}
Akwei~\cite[Corollary~4.5, Theorem~5.1 and Proposition~5.2]{AkweiRamp}
proved the sharp bound $ab\geq8/9$ for two-sided smoothing with
nonnegative kernels. His ramp $2x$ on $[0,1]$ is $w_0(1-x)$. The renewal profiles
agree up to translation and reflection.
Akwei discretizes the ramp. Proposition~\ref{prop:finite-strong}
retains it and adjusts the boundary profile.
Akwei's October report~\cite[(5.4) and Appendix~D]{AkweiSym} gives
the mixture of centered uniform windows in~\eqref{sym:eq:mixture}.
His discrete weights differ from those in~\eqref{sym:eq:discretization}.

\textit{The product bound and the diameter.}
Chen~\cite[Lemma~8.3]{Chen} proved an equivalent form of
Lemma~\ref{dual:autocorrelation} using weak derivatives.
The proof here uses Laplace and Fourier transforms.
The trial measure~\eqref{dual:nu-positive} and the ensuing energy
calculation agree with~\cite[(8.13)--(8.15)]{Chen}.
For the mean kernel $K$ in Proposition~\ref{prop:wt-lower},
coverage and Cauchy--Schwarz give $C_K(T)\leq T+\alpha$
for $T\geq\sigma$ in Chen's notation. Thus
\cite[Theorem~8.1]{Chen} also yields
$\alpha\geq8/(9K(0))\geq8/(9\beta)$.
Chen's Lemma~4.4 gives the boundary correction $2/3$ used in
Section~\ref{sec:diameter}.

\textit{WT triples.}
Akwei's 16~November revision~\cite[Remark~4.7]{AkweiNov} treats
nonnegative windows. In their 17~November preprint, Akwei and Williams~\cite[Theorem~1
and Corollary~6]{AW} obtained the three equal infima in Corollary~\ref{cor:optimization}
and proved $\alpha\beta>8/9$ for every finite WT witness, even when
signs are allowed.
Fang~\cite{FangApprox} showed that signed deterministic symmetric
witnesses can approach $\alpha\beta=8/9$. For a single nonnegative
symmetric window, Fang~\cite{FangRamp} later proved a positive gap.

\textit{Distribution.}
Section~\ref{sec:gaps} proves Bado's largest-gap bound
by deriving~\cite[(3)]{Bado} for $r=1$ from a two-block count.
Both positional proofs use a centered indicator. Bado's bound~(26)
is for a fixed strong WT triple. In Theorem~\ref{thm:marks},
the constant and threshold depend only on \mbox{$\gamma$ and $b$}.

Carter, O'Bryant, and Tao~\cite[Addendum, Claims~9.1 and~9.3]{COTvTwo}
report related work on Conjectures~4.1 and~7.1, including a claim by
Utkarsh Singh concerning the three infima.

Among the distinctive features of the present paper are the
Fourier-analytic proof of Lemma~\ref{dual:autocorrelation} and
the support-independent first-moment estimate of Lemma~\ref{lem:cdf},
which yields the uniform positional bounds of
Theorem~\ref{thm:marks} and Corollary~\ref{cor:conjecture}.
Corollary~\ref{cor:real-rulers} also improves the asymptotic lower
bound for real rulers obtained by Notik~\cite[Theorem~3]{Notik}.

\begingroup
\renewcommand{\refname}{Additional references}

\endgroup


\begin{thebibliography}{9}


\bibitem{Bado}
I.~O.~Bado,
\emph{Gap-tail inequalities and sharp positional
stability for dense Golomb rulers},
preprint, 2026.


\bibitem{COT}
D.~Carter, K.~O'Bryant, and T.~Tao,
\emph{On the diameter and distribution of Sidon sets},
\href{https://arxiv.org/abs/2610.36207v1}
{\texttt{arXiv:2610.36207v1}} [math.CO] (2026).

\bibitem{Drakakis}
K.~Drakakis,
\emph{A review of the available construction methods
for Golomb rulers},
Advances in Mathematics of Communications
\textbf{3} (2009), no.~3, 235--250.
\href{https://doi.org/10.3934/amc.2009.3.235}
{doi:10.3934/amc.2009.3.235}.

\bibitem{FaradzhevaEtAl}
M.~P.~Faradzheva, A.~V.~Prikhod'ko, and O.~I.~Kon'kov,
\emph{Antenna arrays based on Golomb rulers made of
copper and superconducting elements},
St.~Petersburg Polytechnical State University Journal.
Physics and Mathematics
\textbf{14} (2021), no.~4, 147--157.
\href{https://doi.org/10.18721/JPM.14411}
{doi:10.18721/JPM.14411}.

\bibitem{Notik}
E.~Notik,
\emph{Golomb rulers with real marks: the real
and integer optima agree up to ten marks},
\href{https://arxiv.org/abs/2611.22656v1}
{\texttt{arXiv:2611.22656v1}} [math.CO] (2026).

\bibitem{ThingShumRao}
V.~L.~L.~Thing, P.~Shum, and M.~K.~Rao,
\emph{Channel allocation algorithm for WDM systems},
Optics Express
\textbf{11} (2003), no.~11, 1322--1327.
\href{https://doi.org/10.1364/OE.11.001322}
{doi:10.1364/OE.11.001322}.

\end{thebibliography}

\begin{thebibliography}{99}
\setcounter{enumiv}{6}

\bibitem{AkweiRamp}
J.~Akwei,
\emph{The limit of vector-valued smoothing for Sidon sets is
{\small$2\sqrt{2}/3$}}, manuscript dated 26 September 2026.
\href{https://github.com/johnakwei/Science/blob/15609b5ab23a9b5abb4e37684ce5071c7fadb6e5/The_limit_of_vector-valued_smoothing_for_Sidon_sets.pdf}{GitHub version of 5 October 2026}.

\bibitem{AkweiSym}
J.~Akwei,
\emph{A data science analysis of Erd\H{o}s Problem 30},
\href{https://github.com/johnakwei/Science/blob/f35755609cd36aad6bba7f315dca9e9765ba4441/A_Data_Science_Analysis_of_Erdos_Problem_30_V6.pdf}{version~6}, 21 October 2026.

\bibitem{Chen}
H.~Chen,
\emph{An explicit second-order bound for Sidon sets and the limit of
the fixed-kernel energy method}, version~3, Zenodo, 10 October 2026.
\href{https://doi.org/10.5281/zenodo.23273526}{doi:10.5281/zenodo.23273526}.

\bibitem{AkweiNov}
J.~Akwei,
\emph{The limit of vector-valued smoothing for Sidon sets is
{\small$2\sqrt{2}/3$}},
\href{https://github.com/johnakwei/Science/blob/c61297038c3291a34d7e4729a7bfc45796e81ab0/limit_vector_smoothing.pdf}{revision of 16 November 2026}.

\bibitem{AW}
J.~Akwei and A.~Williams,
\emph{The sharp WT-triple bound: stability and witness width},
Zenodo, 17 November 2026.
\href{https://doi.org/10.5281/zenodo.24326518}{doi:10.5281/zenodo.24326518}.

\bibitem{FangApprox}
C.~Fang,
\emph{Deterministic symmetric approximation of Sidon window--table
witnesses}, \href{https://hexagonmath.org/2611.01336v1}{Hexagon
\texttt{2611.01336v1}}, 29 November 2026.

\bibitem{FangRamp}
C.~Fang,
\emph{The even ramp factor in the Sidon window--table problem},
\href{https://hexagonmath.org/2612.00307v1}{Hexagon
\texttt{2612.00307v1}}, 3 December 2026.

\bibitem{COTvTwo}
D.~Carter, K.~O'Bryant, and T.~Tao,
\emph{On the diameter and distribution of Sidon sets},
\href{https://arxiv.org/abs/2610.36207v2}{\texttt{arXiv:2610.36207v2}},
14 December 2026, \S9.

\end{thebibliography}
\end{document}